\documentclass{article}
\usepackage{graphicx} 

\title{Almost Lie ring theory}
\author{Moreno Invitti}
\date{}
\usepackage{graphicx} 

\def\notind#1#2{#1\setbox0=\hbox{$#1x$}\kern\wd0
\hbox to 0pt{\mathchardef\nn=12854\hss$#1\nn$\kern1.4\wd0\hss}
\hbox to 0pt{\hss$#1\mid$\hss}\lower.9\ht0 \hbox to 0pt{\hss$#1\smile$\hss}\kern\wd0}

\usepackage{amsfonts}
\usepackage[utf8]{inputenc}

\usepackage{xcolor}
\usepackage{tikz-cd}
 \usepackage{amscd,amsmath}
\usepackage{amssymb}
\usepackage{wasysym}
\usepackage{amsmath}
\usepackage{amsthm}
\usepackage{amsthm}
\usepackage{thmtools}
\usepackage{thm-restate}

\usepackage{tikz-cd}
 \usepackage{amscd,amsmath}

\usepackage{amsthm}
\usepackage{thmtools}
\usepackage{thm-restate}
\def\Ind#1#2{#1\setbox0=\hbox{$#1x$}\kern\wd0\hbox to 0pt{\hss$#1\mid$\hss}
\lower.9\ht0\hbox to 0pt{\hss$#1\smile$\hss}\kern\wd0}

\DeclareMathOperator{\ad}{ad}
\DeclareMathOperator{\im}{im}

\DeclareMathOperator{\End}{End}

\def\notind#1#2{#1\setbox0=\hbox{$#1x$}\kern\wd0
\hbox to 0pt{\mathchardef\nn=12854\hss$#1\nn$\kern1.4\wd0\hss}
\hbox to 0pt{\hss$#1\mid$\hss}\lower.9\ht0 \hbox to 0pt{\hss$#1\smile$\hss}\kern\wd0}

\usepackage{amsmath} 
\usepackage{amssymb}
\usepackage{tikz-cd}
 \usepackage{amscd,amsmath}
\usepackage{subfigure}
\usepackage{csquotes} 

\newtheorem{theorem}{Theorem}[section]

\newtheorem*{theorem*}{Theorem}
\newtheorem{fact}[theorem]{Fact}
\newtheorem{question}[theorem]{Question}
\newtheorem{corollary}[theorem]{Corollary}

\newtheorem{lemma}[theorem]{Lemma}

\newtheorem*{Sch}{Schlichting's Theorem}

\newtheorem*{thmB,2}{Theorem E, Second version}

\theoremstyle{definition}

\newtheorem{definition}[theorem]{Definition}

\usepackage{booktabs}
\usepackage{caption}
\usepackage{amssymb}
\usepackage{tikz-cd}
\usepackage{mathptmx} 
\usepackage{graphicx} 

\usepackage{amsthm}
\usepackage{amsthm,xcolor}
\usepackage{hyperref}
\begin{document}
\maketitle
\begin{abstract}
    We study hereditarily $\widetilde{\mathfrak{M}}_c$-Lie rings. In particular, we establish the existence of definable envelopes for nilpotent and soluble Lie subrings. These two results are fundamental in proving that the Fitting ideal of a hereditarily $\widetilde{\mathfrak{M}}_c$-Lie ring is definable and nilpotent, and that the radical ideal of a finite-dimensional Lie ring is definable and soluble.
\end{abstract}
\section{Introduction}\label{IntroLieRing}
Lie algebras are a cornerstone of modern algebra. A large body of research has focused on Lie algebras over algebraically closed fields in characteristic $0$, particularly over $\mathbb{C}$. The principal achievement in this direction is a complete classification of simple Lie algebras of finite linear dimension over $\mathbb{C}$, and, in general, over algebraically closed fields of characteristic $0$ \cite{serre1966algebres}. Another central theorem, derived from the previous one, was obtained by Cartan, who classified the simple Lie algebras of finite linear dimension over $\mathbb{R}$ (see \cite{helgason1979differential} for the classification and \cite{knapp1996quick} for a concise proof).\\
Lie rings are natural generalisations of Lie algebras. They are, intuitively, Lie algebras without any underlying vector space, and they play a fundamental role in group theory, particularly through the famous Lazard correspondence \cite{lazard1954groupes}. Lazard's result is a key tool in the solution of the restricted Burnside problem by Zelmanov \cite{zel1991solution,zel1992solution}.\\
Infinite Lie rings cannot be classified in general, unless we add some notion of model-theoretic \emph{tameness}. The case in which \emph{tame} is substituted by finite Morley rank has already been studied by Nesin \cite{nesin1989non}. Rosengarten \cite{rosengarten1991aleph} classified Lie rings of Morley rank up to three and characteristic at least $5$. The striking result by Deloro and Tindzogho Ntsiri \cite{deloro2023simple} was the proof that a Lie ring of Morley rank four and characteristic at least five is necessarily non-simple.\\
Finite Morley rank is not the only model-theoretic framework in which Lie rings exhibit tame behaviour. For instance, Zamour \cite{zamour2025quelques} proved a version of Engel's Theorem for \emph{$\mathfrak{M}_c$-Lie rings}, a fundamental class of Lie rings that includes stable Lie rings. In addition, Zamour established the existence of nilpotent (respectively soluble) envelopes for nilpotent (respectively soluble) Lie subrings of a stable Lie ring \cite[Proposition 5.1]{zamour2025quelques}. This article aims to generalise \cite[Proposition 5.1]{zamour2025quelques} to \emph{hereditarily $\widetilde{\mathfrak{M}}_c$}-Lie rings, which include simple (in the model-theoretic sense) Lie rings.
\begin{restatable}{definition}{DefHerMc}\label{Def: DefHerMc}
    Let $\mathfrak{g}$ be a definable Lie ring. Then $\mathfrak{g}$ is \emph{hereditarily $\widetilde{\mathfrak{M}}_c$} if, for every definable subgroup $N$ of $\mathfrak{g}$, there exist $1\leq n,d<\omega$ such that there do not exist $g_1,\ldots,g_n\in \mathfrak{g}$ with $|C_{\mathfrak{g}}(g_1,\ldots,g_i/N):C_{\mathfrak{g}}(g_1,\ldots,g_i,g_{i+1}/N)|\geq d$ for every $1\leq i\leq n-1$.
\end{restatable}
The main theorems of the article are the following.
\begin{restatable}{Maintheorem}{DefEnvNil}\label{Mthm: DefEnvNil}
Let $\mathfrak{g}$ be a definable hereditarily $\widetilde{\mathfrak{M}}_c$-Lie ring, and let $\mathfrak{h}$ be a nilpotent ideal. Then there exists a definable nilpotent ideal $\mathfrak{b}$ that contains $\mathfrak{h}$.
\end{restatable}
\begin{restatable}{Maintheorem}{DefEnvSol}\label{Mthm: DefEnvSol}
Let $\mathfrak{g}$ be a definable hereditarily $\widetilde{\mathfrak{M}}_c$-Lie ring, and let $\mathfrak{h}$ be a soluble Lie subring. Then there exists a definable soluble Lie ring $\mathfrak{b}$ that contains $\mathfrak{h}$ such that $N_{\mathfrak{g}}(\mathfrak{b})\geq N_{\mathfrak{g}}(\mathfrak{h})$.
\end{restatable}
The research on definable envelopes in the group case has a long history. In the stable case, the existence of definable envelopes for both soluble and nilpotent subgroups was proved by Poizat \cite{poizat}, and later extended to the simple case by Milliet \cite{milliet2017definable}. The existence of definable envelopes for nilpotent subgroups was proved in \cite{AdamaEnv} in the NIP case, and by Altinel and Baginski \cite{altinel2014definable} for $\mathfrak{M}_c$-groups. Another class of groups for which definable envelopes exist for both soluble and nilpotent subgroups is the class of \emph{hereditarily $\widetilde{\mathfrak{M}}_c$-groups}, as proved by Hempel \cite{hempel}. Our proofs in the Lie ring framework take inspiration from \cite{hempel}, even though we cannot rely on the main tool used in \cite{hempel}: Schlichting's Theorem \cite{schlichting1980operationen}, which we recall. The observation on definable subgroups is proved in \cite[Theorem 4.2.4]{wagner2000simple}.
\begin{Sch}
    Let $G$ be a group and $\{G_i\}_{i\in I}$ a uniformly commensurable family of subgroups in $G$. Then there exists a subgroup $H$ in $G$ commensurable with every $G_i$ and invariant under all the automorphisms that fix set-wise the family $\{G_i\}_{i\in I}$. \\
    Moreover, if $G$ is definable and $\{G_i\}_{i\in I}$ is a uniformly commensurable family of uniformly definable subgroups in $G$, then $H$ is definable.
\end{Sch}
As Lie rings do not act by automorphisms, but only by endomorphisms by the adjoint action, we cannot hope to apply Schlichting's Theorem. This problem is overcome by Lemma \ref{almide1}.\\
The existence of definable envelopes is fundamental in the analysis of the \emph{Fitting} and \emph{radical} ideals of a hereditarily $\widetilde{\mathfrak{M}}_c$-Lie ring.
\begin{restatable}{Definition}{FittingRad}\label{Def: FittingRad}
Let $\mathfrak{g}$ be a Lie ring.
\begin{itemize}
    \item The \emph{Fitting ideal} of $\mathfrak{g}$, denoted $F(\mathfrak{g})$, is the sum of all nilpotent ideals of $\mathfrak{g}$.
    \item The \emph{radical ideal} of $\mathfrak{g}$, denoted $R(\mathfrak{g})$, is the sum of all soluble ideals of $\mathfrak{g}$.
\end{itemize}
\end{restatable}
We will prove that the Fitting ideal of a hereditarily $\widetilde{\mathfrak{M}}_c$-Lie ring is definable and nilpotent. In the group case, the definability of the Fitting subgroup was proved by Wagner in the stable case \cite{wagner1995fitting}, by Palacin and Wagner in the simple case \cite{palacin2016fitting}, and later generalised to the hereditarily $\widetilde{\mathfrak{M}}_c$-case by Hempel \cite{hempel}. Following the argument of \cite{hempel}, we prove that the Fitting ideal of a hereditarily $\widetilde{\mathfrak{M}}_c$-Lie ring is definable and nilpotent.
\begin{restatable}{Maintheorem}{Fitting}\label{Mthm: DefFit}
Let $\mathfrak{g}$ be a hereditarily $\widetilde{\mathfrak{M}}_c$-Lie ring. Then $F(\mathfrak{g})$ is nilpotent and definable.
\end{restatable}
It remains open whether the radical ideal of a hereditarily $\widetilde{\mathfrak{M}_c}$-Lie ring is definable and soluble. The radical subgroup was proved to be definable and soluble for superstable groups by Baudisch \cite{baudisch1990superstable}, and for supersimple groups of finite $SU$-rank by Milliet \cite{milliet2013definability}. The stable and simple case remains open, as the hereditarily $\widetilde{\mathfrak{M}}_c$-case. Nevertheless, we prove that the radical of a \emph{finite-dimensional} Lie ring is definable and soluble.
\begin{restatable}{Maintheorem}{SolRadFinDim}
Let $\mathfrak{g}$ be a finite-dimensional Lie ring. Then $R(\mathfrak{g})$ is soluble and definable.
\end{restatable}
Finite-dimensional theories were introduced by Wagner in \cite{wagner2020dimensional}.
\begin{definition}
    A theory $T$ is \emph{finite-dimensional} if there exists a function $\operatorname{dim}$ from the class of all interpretable sets in models of $T$ into $\omega\cup\{-\infty\}$ such that for every formula $\phi(x,y)$, interpretable sets $X,Y$ in $T$ and interpretable function $f$ from $X$ to $Y$, the following hold:
\begin{itemize}
    \item (\emph{Invariance}) If two elements $a$ and $a'$ in some model of $T$ have the same type over $\emptyset$, then $\operatorname{dim}(\phi(x,a))=\operatorname{dim}(\phi(x,a'))$ 
    \item (\emph{Algebraicity}) $\operatorname{dim}(\emptyset)=-\infty$, and $\operatorname{dim}(X)=0$ If and only if $X$ is finite and non-empty;
    \item (\emph{Union}) $\operatorname{dim}(X\cup Y)=\max\{\operatorname{dim}(X),\operatorname{dim}(Y)\}$;
    \item (\emph{Upper Fibration}) If $\operatorname{dim}(f^{-1}(y))\geq k$ for every $y\in Y$, then 
    $$\operatorname{dim}(X)\geq \operatorname{dim}(Y)+k;$$
    \item (\emph{Lower Fibration}) If $\operatorname{dim}(f^{-1}(y))\leq k$ for every $y\in Y$, then 
    $$\operatorname{dim}(X)\leq \operatorname{dim}(Y)+k.$$
\end{itemize}
\end{definition}
Finite-dimensional theories include $o$-minimal theories, theories of finite Lascar rank, and theories of finite $U^{\text{\thorn}}$-rank. Moreover, it follows from \cite{lascar1985groupes} that the Morley rank of a definable group coincides with the Lascar rank, and so it is a dimension in the sense of the previous definition. Therefore, the study of finite-dimensional theories provides a new and uniform approach to these fundamental classes of theories.
\begin{definition}
    A first-order structure $\mathfrak{M}$ is said to be a \emph{finite-dimensional structure} or equivalently a \emph{structure of finite dimension} if the theory $T(\mathfrak{M})$ is finite-dimensional.
\end{definition}
It follows from Theorem \ref{ThmB} that finite-dimensional Lie rings are hereditarily $\widetilde{\mathfrak{M}}_c$-Lie rings, and so the results of Section \ref{AlmostLiering} applies to this case. Finite-dimensional Lie rings are intensely analysed in \cite{invitti2026lie}.
\subsection{Ai Disclosure}
Chat-Gpt (Astra 6.3) has been used only to check grammatical and mathematical errors. No results in the paper was proved using AI.
\section{Preliminaries}\label{Preliminaries}
In this section, we introduce the tools necessary in this article.
We begin by recalling the definition of a Lie ring.
\begin{definition}
    A \emph{Lie ring} $(\mathfrak{g},+,[\cdot,\cdot])$ is an abelian group $(\mathfrak{g},+)$ with a map 
    $$[\cdot,\cdot]:\mathfrak{g}\times \mathfrak{g}\to \mathfrak{g}$$
    such that 
    \begin{itemize}
        \item $[\cdot,\cdot]$ is bilinear;
        \item $[\cdot,\cdot]$ is alternating, i.e. $[g,g]=0$ for all $g\in \mathfrak{g}$;
        \item $[\cdot,\cdot]$ satisfies the \emph{Jacobi identity}: for every $g_1,g_2,g_3\in \mathfrak{g}$, we have that $$[g_1,[g_2,g_3]]+[g_3,[g_1,g_2]]+[g_2,[g_3,g_1]]=0.$$ 
    \end{itemize}
    The map $[\cdot,\cdot]$ is called the \emph{(Lie) bracket} on $\mathfrak{g}$.
\end{definition}
A basic example of a Lie ring is the additive group of endomorphisms of an abelian group $A$ equipped with the bracket $[f,g]:=f\circ g-g\circ f$, where $\circ$ denotes the composition in $\End(A)$.\\
The definitions of \emph{Lie subring} and \emph{ideal} for Lie rings resemble those for Lie algebras.
\begin{definition}
    A subgroup $\mathfrak{c}\leq \mathfrak{g}$ is a \emph{Lie subring}, denoted $\mathfrak{c}\sqsubseteq \mathfrak{g}$, if $\mathfrak{c}$ is closed under $[\cdot,\cdot]$. A Lie subring $\mathfrak{c}$ is an \emph{ideal} in $\mathfrak{g}$, denoted $\mathfrak{c}\mathrel{\unlhd}\mathfrak{g}$, if $[g,\mathfrak{c}]\leq \mathfrak{c}$ for all $g\in \mathfrak{g}$. 
\end{definition}
We define the notion of a \emph{Lie ring homomorphism}.
\begin{definition}
    Let $\mathfrak{g}$ and $\mathfrak{h}$ be two Lie rings. A map $\phi:\mathfrak{g}\to \mathfrak{h}$ is a \emph{Lie ring homomorphism} if $\phi$ is a homomorphism of abelian groups from $(\mathfrak{g},+)$ to $(\mathfrak{h},+)$ such that $\phi([g,g'])=[\phi(g),\phi(g')]$ for every $g,g'\in \mathfrak{g}$.
\end{definition}
We now focus on the \emph{action of a Lie ring} on an abelian group.
\begin{definition}
 Let $\mathfrak{g}$ be a Lie ring. A \emph{$\mathfrak{g}$-module}, or simply a module, is a triple $(\mathfrak{g},V,\cdot)$ with $V$ an abelian group and $\cdot:\mathfrak{g}\times V\to V$ a map that induces a homomorphism of Lie rings $\phi:\mathfrak{g}\to \End(V)$ given by $\phi(g)(v)=g\cdot v$. The map $\phi$ is called the \emph{representation} of $\mathfrak{g}$ over $V$. Equivalently, we say that $\mathfrak{g}$ \emph{acts} on $V$. We usually omit $\cdot$.
\end{definition}
In this article, all the modules considered are \emph{definable}: the Lie ring $\mathfrak{g}$, the group $V$, and the map $\cdot$ are all definable.\\
An important generalisation of $\mathfrak{g}$-submodules is provided by \emph{almost invariant $\mathfrak{g}$-sub\-gro\-ups} (Definition \ref{Def:AlmInv}), introduced in Section \ref{AlmostLiering}.\\
A key representation associated with each Lie ring is the \emph{adjoint representation} $\ad$.
\begin{definition}
     Let $\mathfrak{g}$ be a Lie ring. Then $(\mathfrak{g},(\mathfrak{g},+))$ is a $\mathfrak{g}$-module with $\phi=\ad$, where the map $\ad_g:\mathfrak{g}\to\mathfrak{g}$ is defined by $\ad_g(g')=[g,g']$.
\end{definition}
Clearly, the $\mathfrak{g}$-submodules for the adjoint action are exactly the ideals of $\mathfrak{g}$.
\emph{Centralisers} play a central role in the study of Lie ring modules.
\begin{definition}
     Let $\mathfrak{g}$ be a Lie ring and $V$ a $\mathfrak{g}$-module, and let $A\leq V$.\\
    For $X$ a subset of $V$, and $\mathfrak{h}$ a Lie subring of $\mathfrak{g}$, we define the \emph{centraliser of $X$ in $\mathfrak{h}$ over $A$} as the subgroup 
    $$C_{\mathfrak{h}}(X/A):=\bigcap_{x\in X} C_{\mathfrak{h}}(x/A):=\bigcap_{x\in X}\{h\in \mathfrak{h}:\ hx\in A\}.$$
    Now let $W\leq V$ and $H\subseteq \mathfrak{g}$. We define the \emph{centraliser of $H$ in $W$ over $A$} as the subgroup
    $$C_{W}(H/A):=\bigcap_{h\in H} C_{W}(h/A):=\bigcap_{h\in H}\{w\in W:\ hw\in A\}.$$
\end{definition}
We now show that, if $A$ is a $\mathfrak{g}$-submodule of $V$, then $C_{\mathfrak{g}}(B/A)$ is an ideal for every $\mathfrak{g}$-submodule $B$. Moreover $C_V(\mathfrak{h}/A)$ is a $\mathfrak{g}$-submodule for every ideal $\mathfrak{h}$. An analogous result for \emph{almost centralisers} is proved in Section \ref{AlmostLiering} (Lemma \ref{DefZ}).
\begin{lemma}\label{IdeCenAct}
    Let $\mathfrak{g}$ be a Lie ring. Let $V$ be a $\mathfrak{g}$-module and $A\leq V$ a $\mathfrak{g}$-submodule.
    \begin{enumerate}
        \item If $B\leq V$ is a $\mathfrak{g}$-submodule, then $C_{\mathfrak{g}}(B/A)$ is an ideal of $\mathfrak{g}$;
        \item if $\mathfrak{h}\mathrel{\unlhd}\mathfrak{g}$ is an ideal of $\mathfrak{g}$, then $C_{V}(\mathfrak{h}/A)$ is a $\mathfrak{g}$-submodule. 
    \end{enumerate} 
\end{lemma}
\begin{proof}
    (1) It suffices to show that, for every $g\in \mathfrak{g}$ and $c\in C_{\mathfrak{g}}(B/A)$, the element $[g,c](b)$ belongs to $A$ for every $b\in B$. Since $\mathfrak{g}$ acts as a Lie ring on $V$,
    $$[g,c](b)=g(c(b))-c(g(b))\in g(A)+c(B)\leq A+A\leq A,$$
    as $A,B$ are $\mathfrak{g}$-submodules.\\
    (2) It suffices to check that, for every $g\in \mathfrak{g}$, $c\in C_V(\mathfrak{h}/A)$ and $h\in \mathfrak{h}$, we have $h(gc)\in A$.
    By the definition of action, 
    $$h(gc)=[h,g](c)+g(h(c))\in A$$
    since $[h,g]\in \mathfrak{h}$.
\end{proof}
%
One may also identify the centralisers for a module $(\mathfrak{g},V)$ as centralisers of the Lie ring $\mathfrak{g}\ltimes V$ defined as follows.
\begin{definition}\label{Def: SemiDirPro}
    Let $\mathfrak{g}$ be a Lie ring, and $(\mathfrak{g},V)$ a $\mathfrak{g}$-module. Let 
    $$[\cdot,\cdot]:(\mathfrak{g}\times V) \times (\mathfrak{g}\times V)\to \mathfrak{g}\times V$$
    be the map defined by 
    $$\big((g,v),(g',v')\big)\mapsto[(g,v),(g',v')]:=([g,g'],gv'-g'v).$$
    Then the structure $\mathfrak{g}\ltimes V:=(\mathfrak{g}\times V,+,[\cdot,\cdot])$ is a Lie ring.
\end{definition}
We define \emph{nilpotency} and \emph{solubility} for Lie rings.
\begin{definition}
Let $\mathfrak{g}$ be a Lie ring. 
\begin{itemize}
    \item The Lie ring $\mathfrak{g}$ is \emph{abelian} if $\mathfrak{g}=Z(\mathfrak{g})$, where $Z(\mathfrak{g})=C_{\mathfrak{g}}(\mathfrak{g})$;
    \item The Lie ring $\mathfrak{g}$ is \emph{nilpotent} if there exists a chain
        $$\mathfrak{g}=\mathfrak{g}_0\mathrel{\unrhd} \mathfrak{g}_1\mathrel{\unrhd}\ldots\mathrel{\unrhd}\mathfrak{g}_n=0$$
        of ideals of $\mathfrak{g}$ such that $[\mathfrak{g},\mathfrak{g}_i]\leq \mathfrak{g}_{i+1}$ for each $i\leq n-1$;
    \item The Lie ring $\mathfrak{g}$ is \emph{soluble} if there exists a chain
        $$\mathfrak{g}=\mathfrak{g}_0\mathrel{\unrhd} \mathfrak{g}_1\mathrel{\unrhd}\ldots\mathrel{\unrhd} \mathfrak{g}_n=0$$
        of ideals of $\mathfrak{g}$ such that $[\mathfrak{g}_i,\mathfrak{g}_i]\leq \mathfrak{g}_{i+1}$ for each $i\leq n-1$.
\end{itemize}
\end{definition}
Solubility is linked to a fundamental series of ideals: the \emph{derived series}.
\begin{definition}
    Let $\mathfrak{g}$ be a Lie ring, and let $H\leq \mathfrak{g}$ be a subgroup. We denote by $[\mathfrak{g},H]\leq \mathfrak{g}$ the subgroup $\langle [g,H]:\ g\in \mathfrak{g}\rangle_+$.\\
    We define the ideals $\mathfrak{g}^{(i)}\mathrel{\unlhd} \mathfrak{g}$ by induction as follows:
    \begin{itemize}
        \item $\mathfrak{g}^{(0)}=\mathfrak{g}$;
        \item $\mathfrak{g}^{(i+1)}=[\mathfrak{g}^{(i)},\mathfrak{g}^{(i)}]$.
    \end{itemize}
    The series $\big(\mathfrak{g}^{(i)}\big)_{i\in \mathbb{N}}$ is called the \emph{derived series} of $\mathfrak{g}$.
\end{definition}
The proof of the following lemma is immediate.
\begin{lemma}
    Let $\mathfrak{g}$ be a Lie ring. Then $\mathfrak{g}$ is soluble if and only if there exists some $n\in\ \mathbb{N}$ such that $\mathfrak{g}^{(n)}=0$.
\end{lemma}
Nilpotency is characterized by the \emph{lower central series} $\big(\mathfrak{g}^{[n]}\big)_{n<\omega}$.
\begin{definition}
    Let $\mathfrak{g}$ be a Lie ring. We define $\mathfrak{g}^{[n]}$ by induction as follows:
    \begin{itemize}
        \item $\mathfrak{g}^{[0]}=\mathfrak{g}$;
        \item $\mathfrak{g}^{[n+1]}=[\mathfrak{g},\mathfrak{g}^{[n]}]$.
    \end{itemize}
\end{definition}
The proof of the following lemma is immediate.
\begin{lemma}
    Let $\mathfrak{g}$ be a Lie ring. $\mathfrak{g}$ is nilpotent if and only if there exists some $n\in\ \mathbb{N}$ such that $\mathfrak{g}^{[n]}=0$.
\end{lemma}
We now introduce the \emph{iterated centralisers}.
\begin{definition}\label{Def: IteAlmCen}
    Let $\mathfrak{g}$ be a Lie ring, $X\subseteq \mathfrak{g}$.
    We define the \emph{iterated centraliser} of a subset $X\subseteq \mathfrak{g}$ as follows:
    \begin{itemize}
    \item $C^0_{\mathfrak{g}}(X)=\{0\}$;
        \item $C^{i+1}_{\mathfrak{g}}(X)=C_{\mathfrak{g}}(X/C^{i}_{\mathfrak{g}}(X))$.
    \end{itemize}
\end{definition}
In general, the centraliser $C_{\mathfrak{g}}(X/H)$ is only a subgroup of $\mathfrak{g}$. If $H$ is an ideal, then $C_{\mathfrak{g}}(X/H)$ is a Lie subring of $\mathfrak{g}$. Indeed, for every $c,c'\in C_{\mathfrak{g}}(X/H)$, 
$$[[c,c'],X]\leq[[X,c],c']+[[c',X],c]\leq [H,c']+[H,c]\leq H+H\leq H.$$
Typical examples of iterated centralisers, which are linked to the nilpotency of $\mathfrak{g}$, are the \emph{iterated centers of $\mathfrak{g}$}.
\begin{definition}
    We define recursively the \emph{$n$-center of $\mathfrak{g}$}, denoted $Z_n(\mathfrak{g})$, as follows:
    \begin{itemize}
        \item $Z_0(\mathfrak{g})=\{0\}$;
        \item $Z_{n+1}(\mathfrak{g})\mathrel{\unlhd} \mathfrak{g}$ such that $Z_{n+1}(\mathfrak{g})/Z_n(\mathfrak{g})=C_{\mathfrak{g}}(\mathfrak{g}/Z_n(\mathfrak{g}))$.
    \end{itemize}
\end{definition}
The following lemmas are direct applications of the definitions.
\begin{lemma}
    Let $\mathfrak{g}$ be a Lie ring. Then $Z_i(\mathfrak{g})$ is an ideal of $\mathfrak{g}$ for every $i\in \mathbb{N}$. Moreover, the Lie ring $\mathfrak{g}$ is nilpotent if and only if there exists some $n\in \mathbb{N}$ such that $Z_n(\mathfrak{g})=\mathfrak{g}$.
\end{lemma}
We now introduce the notion of \emph{normaliser} of a Lie subring.
\begin{definition}
    Let $\mathfrak{g}$ be a Lie ring and $H\leq \mathfrak{g}$ a Lie subring. The \emph{normaliser of $H$ in $\mathfrak{g}$}, denoted $N_{\mathfrak{g}}(H)$, is the Lie subring 
    $$N_{\mathfrak{g}}(H)=\{g\in \mathfrak{g}:\ [g,H]\leq H\}.$$
\end{definition}
Finally, we recall the definition of \emph{almost containment}.
\begin{definition}
    Let $G$ be a group, and $H,K\leq G$. We say that $H$ is \emph{almost contained} in $K$, denoted $H\apprle K$, if $H\cap K$ has finite index in $H$. We say that $H$ and $K$ are \emph{commensurable}, denoted $H\sim K$, if $H\apprle K$ and $K\apprle H$.
\end{definition}
\section{Hereditarily $\widetilde{\mathfrak{M}}_c$-Lie rings}\label{AlmostLiering}
In this section, we introduce a collection of tools that play a fundamental role in the study of hereditarily $\widetilde{\mathfrak{M}}_c$-Lie rings. There are analogous notions for groups (see \cite{hempel}). We recall the definition of hereditarily $\widetilde{\mathfrak{M}}_c$-Lie rings.
\DefHerMc*
We also define the notion of \emph{minimal $\widetilde{\mathfrak{M}}_c$-dimension}.
\begin{definition}\label{Def: McDim}
    Let $\mathfrak{g}$ be a hereditarily $\widetilde{\mathfrak{M}}_c$-Lie ring, and let $\mathfrak{h}\sqsubseteq \mathfrak{g}$ be a definable Lie subring. Let $\mathcal{C}:=\{C_{\mathfrak{h}}(g_i)\}_{i\in I}$ be a family of centralisers in $\mathfrak{h}$ of elements of $\mathfrak{g}$. A finite intersection $C$ of elements in $\mathcal{C}$ is said to have \emph{minimal $\widetilde{\mathfrak{M}}_c$-dimension} if $C\cap C_{\mathfrak{h}}(g_i)$ has finite index in $C$ for every $C_{\mathfrak{h}}(g_i)\in \mathcal{C}$.
\end{definition}
Note that, by the hereditarily $\widetilde{\mathfrak{M}}_c$ hypothesis, for every family $\mathcal{C}$ of centralisers, there exists a finite intersection $C$ of elements of the family with minimal $\widetilde{\mathfrak{M}}_c$-dimension.\\
We define the \emph{almost centralisers} of a $\mathfrak{g}$-module.
\begin{definition}
    Let $\mathfrak{g}$ be a Lie ring and $(\mathfrak{g},V)$ a $\mathfrak{g}$-module. Let $A,B\leq V$ and $H\leq \mathfrak{g}$. We define:
\begin{itemize}
    \item The \emph{almost centraliser of $B$ in $\mathfrak{g}$ over $A$}, denoted $\widetilde{C}_{\mathfrak{g}}(B/A)$, as 
    $$\widetilde{C}_{\mathfrak{g}}(B/A)=\{g\in \mathfrak{g}:\ g\cdot B\apprle A\}.$$
    \item The \emph{almost centraliser of $H$ in $V$ over $A$}, denoted $\widetilde{C}_V(H/A)$ as 
    $$\widetilde{C}_V(H/A)=\{v\in V:\ H\cdot v\apprle A\}.$$
\end{itemize}
\end{definition}
For the Lie ring $\mathfrak{g}$, we define the almost centraliser of a subgroup $A$ over $B$ as the almost centraliser of $A$ over $B$ for the module $(\mathfrak{g},(\mathfrak{g},+))$ equipped with the adjoint action.\\
A fundamental example of an almost centraliser is the \emph{almost center} of a Lie ring $\mathfrak{g}$, denoted by $\widetilde{Z}(\mathfrak{g})$.
\begin{definition}
    Let $\mathfrak{g}$ be a Lie ring. The almost centraliser of $\mathfrak{g}$ in $\mathfrak{g}$ over $\{0\}$ is called the \emph{almost center}, and it is denoted by $\widetilde{Z}(\mathfrak{g}):=\widetilde{C}_{\mathfrak{g}}(\mathfrak{g})$.
\end{definition}
The almost centralisers of a module can be identified as almost centralisers of the Lie ring $\mathfrak{g}\ltimes V$.
The proof of the following lemma is immediate.
\begin{lemma}\label{gtimesV}
    Let $\mathfrak{g}$ be a Lie ring that acts on the abelian group $V$. Let $A,B\leq V$ and $H\leq \mathfrak{g}$ be subgroups. Then $$\{0_{\mathfrak{g}}\}\times \widetilde{C}_V(H/A)=\widetilde{C}_{\mathfrak{g}\ltimes V}(H\times \{0_V\}/\{0_\mathfrak{g}\}\times A)\cap \{0_{\mathfrak{g}}\}\times V$$
    and
    $$\widetilde{C}_{\mathfrak{g}}(B/A)\times \{0_V\}=\widetilde{C}_{\mathfrak{g}\ltimes V}(\{0_{\mathfrak{g}}\}\times B/\{0_\mathfrak{g}\}\times A)\cap \mathfrak{g}\times \{0_V\}.$$
\end{lemma}
We now show that the almost centralisers of a hereditarily $\widetilde{\mathfrak{M}}_c$-Lie ring are definable.
\begin{lemma}\label{DefZ}
    Let $\mathfrak{g}$ be a hereditarily $\widetilde{\mathfrak{M}}_c$-Lie ring, $A,B$ definable subgroups of $\mathfrak{g}$. Then $\widetilde{C}_{\mathfrak{g}}(B/A)$ is definable.
\end{lemma}
\begin{proof}
     It suffices to prove that there is a bound on $|B:C_{B}(g/A)|$ for $g\in \widetilde{C}_{\mathfrak{g}}(B/A)$. Assume otherwise. Then for every $m\in \mathbb{N}$, there exists some $g\in \widetilde{C}_{\mathfrak{g}}(B/A)$ such that $|B:C_{B}(g/A)|>m$. Let $n_{AB},d_{AB}$ be given by the hereditarily $\widetilde{\mathfrak{M}}_c$-condition applied to the subgroups $A$ and $B$. Then, by definition, there is no sequence $(g_i)_{i\leq n_{AB}+1}$ of elements of $\mathfrak{g}$ such that 
     $$|C_{B}(g_1,\ldots,g_i/A):C_B(g_1,\ldots,g_{i+1}/A)|\geq d_{AB}$$
     for all $i\leq n_{AB}$. We now construct by induction a sequence $(g_i)_{i\leq n_{AB}+1}$ of elements of $\widetilde{C}_{\mathfrak{g}}(B/A)$ such that  
     $$|C_{B}(g_1,\ldots,g_i/A):C_B(g_1,\ldots,g_{i+1}/A)|\geq d_{AB}$$
     for all $1\leq i\leq n_{AB}$, obtaining a contradiction.
     \begin{itemize}
         \item We can assume $g_1=0$.
         \item Assume now that we have constructed the sequence up to the $ i^ {th} $ element. Since the indices of $C_B(g)$ in $B$ are unbounded, there exists $g_{i+1}\in \widetilde{C}_{\mathfrak{g}}(B/A)$ such that $|B:C_B(g_{i+1}/A)|>d_{AB}N$ for $N=|B:C_B(g_1,\ldots,g_i/A)|$. Then
         \begin{align*}
             N&=|B:C_B(g_1,\ldots,g_i/A)|\\
             &=|B:C_B(g_1,\ldots,g_i,g_{i+1}/A)|/|C_B(g_1,\ldots,g_i/A):C_B(g_1,\ldots,g_i,g_{i+1}/A)|\\
             &<d_{AB}N/|C_B(g_1,\ldots,g_i/A):C_B(g_1,\ldots,g_i,g_{i+1}/A)|.
         \end{align*}
        Therefore, $|C_B(g_1,\ldots,g_i/A):C_B(g_1,\ldots,g_i,g_{i+1}/A)|<d_{AB}$, and the lemma follows.
     \end{itemize}
\end{proof}
We introduce the notion of \emph{iterated almost centraliser} of a Lie ring.
\begin{definition}
    Let $\mathfrak{g}$ be a Lie ring, and let $H\leq \mathfrak{g}$. We define the \emph{$n$-almost centraliser of $H$ in $\mathfrak{g}$} inductively as follows.
    \begin{itemize}
        \item $\widetilde{C}^0_{\mathfrak{g}}(H):=\{0\}$;
        \item $\widetilde{C}^{n+1}_{\mathfrak{g}}(H)\leq \mathfrak{g}$ is the subgroup  $\widetilde{C}_{\mathfrak{g}}^{n+1}(H):=\widetilde{C}_{\mathfrak{g}}(H/\widetilde{C}_{\mathfrak{g}}^{n}(H))$.
    \end{itemize}
\end{definition}
Note that, by Lemma \ref{DefZ}, if $\mathfrak{g}$ is a hereditarily $\widetilde{\mathfrak{M}}_c$-Lie ring and $H$ is definable, then the iterated almost centralisers are definable. Similarly we can define the iterated almost centraliser for a module $(\mathfrak{g},V)$.\\
Typical examples of iterated almost centralisers are the \emph{iterated almost centers}.
\begin{definition}
    Let $\mathfrak{g}$ be a Lie ring. The \emph{$n$-almost center} of $\mathfrak{g}$, denoted $\widetilde{Z}_n(\mathfrak{g})$, is defined by induction as follows: 
    \begin{itemize}
        \item $\widetilde{Z}_0(\mathfrak{g})=\{0\}$;
        \item $\widetilde{Z}_{n+1}(\mathfrak{g})$ as the subgroup of $\mathfrak{g}$ such that  $\widetilde{Z}_{n+1}(\mathfrak{g})/\widetilde{Z}_n(\mathfrak{g})=\widetilde{Z}(\mathfrak{g}/\widetilde{Z}_n(\mathfrak{g}))$.
    \end{itemize}
\end{definition}
It is immediate to verify that the iterated almost centers are characteristic ideals of $\mathfrak{g}$.\\
A basic property of almost centralisers is the following.
\begin{lemma}\label{AlmCenFinInd}
    Let $\mathfrak{g}$ be a Lie ring. Let $H,H_1\leq \mathfrak{g}$ be two commensurable subgroups. Then $\widetilde{C}_{\mathfrak{g}}(H)=\widetilde{C}_{\mathfrak{g}}(H_1)$.
\end{lemma}
\begin{proof}
    Immediate from the definitions.
\end{proof}
An important property of $\widetilde{\mathfrak{M}}_c$-Lie rings is the \emph{symmetry} of the almost centraliser, i.e., for all definable subgroups $H,K,N\leq \mathfrak{g}$ of a hereditarily $\widetilde{\mathfrak{M}}_c$-Lie ring $\mathfrak{g}$, we have that $H\apprle \widetilde{C}_{\mathfrak{g}}(K/N)$ if and only if $K\apprle \widetilde{C}_{\mathfrak{g}}(H/N)$. The proof, which resembles that of groups \cite[Theorem 2.13]{hempel}, is based on the following fact, due to B. H. Neumann \cite[Lemma 4.1]{neumann1954groups}.
\begin{fact}\label{UniTraSub}
    Let $G$ be a group. Then $G$ cannot be covered by finitely many translates of subgroups of infinite index.
\end{fact}
\begin{lemma}\label{sym}
    Let $H,K,N\leq \mathfrak{g}$ be definable subgroups with $\mathfrak{g}$ a definable hereditarily $\widetilde{\mathfrak{M}}_c$-Lie ring. Then $K\apprle \widetilde{C}_{\mathfrak{g}}(H/N)$ if and only if $H\apprle \widetilde{C}_{\mathfrak{g}}(K/N)$.
\end{lemma}
\begin{proof}
    Assume that $K\apprle \widetilde{C}_{\mathfrak{g}}(H/N)$ and, for a contradiction, that $H\not\apprle \widetilde{C}_{\mathfrak{g}}(K/N)$. Then there exists an infinite family $\{h_i\}_{i<\omega}$ of elements of $H$ such that $h_i-h_j\not\in  \widetilde{C}_{\mathfrak{g}}(K/N)$ for $i\neq j$. By Fact \ref{UniTraSub}, the subgroup $K$ cannot be covered by a finite set of translates of finite unions of centralisers of $h_i-h_j$ modulo $N$. Hence, the partial type 
    $$\{k_i\in K:\ i<\omega\}\cup \{ [h_i-h_j,k_r-k_s]\not\in N:i<j<\omega,r<s<\omega\}$$
    is finitely satisfiable. Working in a sufficiently saturated elementary extension, one can find a tuple $(k_i)_{i<\omega}$ that realises this type. Thus, the tuple $(k_i)_{i<\omega}$ is such that $C_{\mathfrak{g}}(k_i-k_j/N)$ does not almost contain $H$, a contradiction. The other direction follows by symmetry.
\end{proof}
By Lemma \ref{gtimesV}, the same result holds for modules $(\mathfrak{g},V)$ such that $\mathfrak{g}\rtimes V$ is hereditarily $\widetilde{\mathfrak{M}}_c$. 
\begin{lemma}\label{symact}
  Let $\mathfrak{g}$ be a Lie ring acting on an abelian group $V$ such that $\mathfrak{g}\ltimes V$ is hereditarily $\widetilde{\mathfrak{M}}_c$. Let $H\subseteq \mathfrak{g}$ be a definable subgroup, and let $A,N\leq V$ be definable subgroups. Then $H\apprle \widetilde{C}_{\mathfrak{g}}(A/N)$ if and only if $A\apprle \widetilde{C}_V(H/N)$. 
\end{lemma}
An immediate application of Lemma \ref{sym} is that $\widetilde{C}_{\mathfrak{g}}(\widetilde{C}_{\mathfrak{g}}(H))\apprge H$ for every definable subgroup $H$ of $\mathfrak{g}$.
\begin{corollary}\label{Cor: DouAlmCen}
Let $\mathfrak{g}$ be a definable hereditarily $\widetilde{\mathfrak{M}}_c$-Lie ring, and let $H\leq \mathfrak{g}$ be a definable subgroup. Then $\widetilde{C}_{\mathfrak{g}}(\widetilde{C}_{\mathfrak{g}}(H))\apprge H$.
\end{corollary}
We now introduce new notions of nilpotency and solubility, namely \emph{almost nilpotency} and \emph{almost solubility}. They arise in the hereditarily $\widetilde{\mathfrak{M}}_c$-setting as a natural generalisation of the usual nilpotency and solubility of Lie rings, and the definitions resemble those of groups \cite{hempel}. We prove in Section \ref{DEfEnv} that, in hereditarily $\widetilde{\mathfrak{M}}_c$-Lie rings, almost nilpotency (respectively, solubility) implies virtual nilpotency (respectively, solubility). These results are fundamental in the analysis of the Fitting and radical ideals. We first define \emph{almost nilpotency} and \emph{virtual nilpotency}.
\begin{definition}
    A Lie ring $\mathfrak{g}$ is \emph{almost nilpotent} if there exists some $n\in \mathbb{N}$ such that $\mathfrak{g}=\widetilde{Z}_n(\mathfrak{g})$. The minimal $n\in \mathbb{N}$ such that $\mathfrak{g}=\widetilde{Z}_n(\mathfrak{g})$ is called the \emph{almost nilpotency class} of $\mathfrak{g}$. The Lie ring $\mathfrak{g}$ is \emph{almost abelian} if it has almost nilpotency class equal to $1$.
\end{definition}
\begin{definition}
    A Lie ring $\mathfrak{g}$ is \emph{virtually nilpotent} if it has a nilpotent Lie subring of finite index.
\end{definition}
We now define \emph{almost soluble} and \emph{virtually soluble} Lie rings. 
\begin{definition}\label{Def:AlmSol}
    A Lie ring $\mathfrak{g}$ is \emph{almost soluble} if there exists a series 
    $$\mathfrak{g}=\mathfrak{g}_0\geq\ldots\geq \mathfrak{g}_n=\{0\}$$
    of $\mathfrak{g}$-ideals such that $\mathfrak{g}_{i-1}/\mathfrak{g}_i$ is almost abelian. The series $(\mathfrak{g}_i)_{i\leq n}$ is called an \emph{almost abelian series} of $\mathfrak{g}$. An almost soluble ideal $I$ of $\mathfrak{g}$ has an \emph{ideal almost abelian series} if it admits an almost abelian series $(I_i)_{i\leq n}$ such that $I_i\mathrel{\unlhd}\mathfrak{g}$ for every $i\leq n$. The \emph{almost solubility class} of a Lie ring $\mathfrak{g}$ is the length of a minimal ideal almost abelian series of $\mathfrak{g}$, if it exists.
\end{definition}
\begin{definition}
    A Lie ring $\mathfrak{g}$ is \emph{virtually soluble} if it has a soluble Lie subring of finite index.
\end{definition}
The virtual nilpotency trivially implies the almost nilpotency.
\begin{lemma}\label{VirNilImpAlmNil}
    Let $\mathfrak{g}$ be a Lie ring. If $\mathfrak{g}$ is virtually nilpotent, then $\mathfrak{g}$ is almost nilpotent.
\end{lemma}
\begin{proof}
    Let $\mathfrak{g}$ be a Lie ring and $\mathfrak{h}\sqsubseteq \mathfrak{g}$ a nilpotent Lie subring of finite index. We prove the lemma by induction on the nilpotency class of $\mathfrak{h}$.
    \begin{itemize}
        \item If $\mathfrak{h}$ is abelian, then $C_{\mathfrak{g}}(h)$ contains $\mathfrak{h}$ for every $h\in \mathfrak{h}$. Since $\mathfrak{h}$ has finite index in $\mathfrak{g}$, we have that $\mathfrak{h}\leq \widetilde{Z}(\mathfrak{g})$. Thus $\mathfrak{g}/\widetilde{Z}(\mathfrak{g})$ is finite and $\widetilde{Z}_2(\mathfrak{g})=\mathfrak{g}$, so we conclude that $\mathfrak{g}$ is almost nilpotent.
        \item Assume that $\mathfrak{h}$ has nilpotency class $n+1$. The Lie subring $Z(\mathfrak{h})$ is centralised by $\mathfrak{h}$, and so $\widetilde{Z}(\mathfrak{g})$ contains $Z(\mathfrak{h})$. Therefore, the Lie subring $\mathfrak{h}+\widetilde{Z}(\mathfrak{g})/\widetilde{Z}(\mathfrak{g})$ is nilpotent of nilpotency class at most $n$ and has finite index in $\mathfrak{g}/\widetilde{Z}(\mathfrak{g})$. By the induction hypothesis, we have that $\mathfrak{g}/\widetilde{Z}(\mathfrak{g})$, and so also $\mathfrak{g}$, is almost nilpotent.
    \end{itemize}
\end{proof}
The next lemma follows directly from the definitions.
\begin{lemma}\label{TriAlmCenIte}
    Let $\mathfrak{g}$ be a Lie ring acting on an abelian group $V$, and assume that $\widetilde{C}^{n}_V(\mathfrak{g})\sim \widetilde{C}^{n-1}_V(\mathfrak{g})$. Then $\widetilde{C}^n_V(\mathfrak{g})=\widetilde{C}^{n+1}_V(\mathfrak{g})$, i.e.,  $\widetilde{C}_{V/\widetilde{C}^{n}_V(\mathfrak{g})}(\mathfrak{g})$ is trivial.
\end{lemma}
\begin{proof}
    Let $v\in \widetilde{C}^{n+1}_V(\mathfrak{g})$, then $C_{\mathfrak{g}}(v/\widetilde{C}^n_V(\mathfrak{g}))\sqsubseteq \mathfrak{g}$ is a Lie subring of finite index. Since $\widetilde{C}^n_V(\mathfrak{g})\sim \widetilde{C}^{n-1}_V(\mathfrak{g})$, the subgroup $\mathfrak{g}(v)$ is almost contained in $\widetilde{C}^{n-1}_V(\mathfrak{g})$, and so $v\in \widetilde{C}^n_V(\mathfrak{g})$.
\end{proof}
The following corollary of Lemma \ref{TriAlmCenIte} is immediate.
\begin{corollary}\label{g/Z(g)}
    Let $\mathfrak{g}$ be a Lie ring such that $\widetilde{Z}(\mathfrak{g})$ is finite. Then $\mathfrak{g}/\widetilde{Z}(\mathfrak{g})$ has trivial almost center.
\end{corollary}
In the analysis of hereditarily $\widetilde{\mathfrak{M}}_c$-Lie rings, \emph{almost invariant subgroups} play a crucial role.
\begin{definition}\label{Def:AlmInv}
Let $\mathfrak{g}$ be a Lie ring, and $V$ a $\mathfrak{g}$-module. Let $W\leq V$ be a subgroup. The Lie subring
$$\widetilde{Stab}_{\mathfrak{g}}(W)=\{g\in \mathfrak{g}:\ g W\apprle W\}$$
is called the \emph{almost stabiliser} of $W$. The subgroup $W$ is said to be \emph{almost invariant} if $\widetilde{Stab}_{\mathfrak{g}}(W)=\mathfrak{g}$.
\end{definition}
When the module is $(\mathfrak{g},(\mathfrak{g},+))$ equipped with the adjoint action, the almost invariant subgroups are called \emph{almost ideals}.
\begin{definition}\label{Def:StrAbsSim}
    Let $\mathfrak{g}$ be a Lie ring, and let $H$ be a subgroup of $\mathfrak{g}$. The \emph{almost normaliser} of $H$, denoted by $\widetilde{N}_{\mathfrak{g}}(H)$, is the almost stabiliser of $H$ for the adjoint action of $\mathfrak{g}$ on $(\mathfrak{g},+)$. An \emph{almost ideal} is a subgroup of $\mathfrak{g}$ that is almost invariant under the adjoint action of $\mathfrak{g}$.
\end{definition}
In the hereditarily $\widetilde{\mathfrak{M}}_c$-setting, almost ideals satisfy the following property.
\begin{lemma}\label{ChaAlmIde}
    Let $\mathfrak{g}$ be a definable hereditarily $\widetilde{\mathfrak{M}}_c$-Lie ring and $H$ a definable subgroup. If $H$ is an almost ideal, then there exists a definable subgroup $H_1\leq H$ of finite index in $H$ such that $[h,\mathfrak{g}]\apprle H_1$ for every $h\in H_1$.
\end{lemma}
\begin{proof}
    By assumption, the subgroup $[g,H]$ is almost contained in $H$ for every $g\in \mathfrak{g}$; equivalently $\mathfrak{g}\leq \widetilde{C}_{\mathfrak{g}}(H/H)$. By Lemma \ref{sym}, the definable subgroup $\widetilde{C}_{\mathfrak{g}}(\mathfrak{g}/H)$ almost contains $H$. Denote $H_1:=\widetilde{C}_{H}(\mathfrak{g}/H)\leq H$, then $H_1$ is a definable subgroup of finite index in $H$ with the desired property.
\end{proof}
The following lemma is a key tool in the proof of the existence of definable envelopes in Section \ref{DEfEnv}. 
\begin{lemma}\label{almide1}
    Let $\mathfrak{g}$ be a Lie ring, and let $K\leq H\leq \mathfrak{g}$ be subgroups. Then $$N_{\mathfrak{g}}(\widetilde{C}_{\mathfrak{g}}(H/K))\geq \widetilde{N}_{\mathfrak{g}}(H)\cap \widetilde{N}_{\mathfrak{g}}(K).$$
\end{lemma}
\begin{proof}
    Let $g\in \widetilde{N}_{\mathfrak{g}}(H)\cap \widetilde{N}_{\mathfrak{g}}(K)$ and $c\in \widetilde{C}_{\mathfrak{g}}(H/K)$. Then 
    $[g,c]\in \widetilde{C}_{\mathfrak{g}}(H/K)$ as
    $$[[g,c],H]\leq [g,[c,H]]+[c,[g,H]]\apprle [g,K]+[c,H]\apprle K.$$
 Since this holds for all $c\in \widetilde{C}_{\mathfrak{g}}(H/K)$ and $g\in \widetilde{N}_{\mathfrak{g}}(H)\cap \widetilde{N}_{\mathfrak{g}}(K)$, the lemma follows.
\end{proof}
An immediate corollary of Lemma \ref{almide1} is the following.
\begin{corollary}\label{C(H/K)AlmId}
    Let $\mathfrak{g}$ be a Lie ring, and let $K\leq H\leq \mathfrak{g}$ be almost ideals. Then $\widetilde{C}_{\mathfrak{g}}(H/K)$ is an ideal of $\mathfrak{g}$.
\end{corollary}
The following corollary is crucial in the proof of the existence of definable envelopes for nilpotent Lie subrings. 
\begin{corollary}
    Let $\mathfrak{g}$ be a Lie ring, and let $H$ be an almost ideal of $\mathfrak{g}$. Then, for every $n\in \mathbb{N}$, the subgroup $\widetilde{C}^n_{H}(H)$ is an almost ideal of $\mathfrak{g}$. We will denote $\widetilde{C}^n_{H}(H)$ by $\widetilde{Z}_n(H)$.
\end{corollary}
\begin{proof}
    We prove the corollary by induction on $n\in \mathbb{N}$. Note that $\widetilde{Z}(H)$ equals $\widetilde{C}_{\mathfrak{g}}(H)\cap H$. Since $\widetilde{C}_{\mathfrak{g}}(H)$ is an ideal by Corollary \ref{C(H/K)AlmId} and $H$ is an almost ideal by assumption, the conclusion follows. Similarly, $\widetilde{Z}_n(H)$ coincides with $\widetilde{C}_{\mathfrak{g}}(H/\widetilde{Z}_{n-1}(H))\cap H$ and $\widetilde{C}_{\mathfrak{g}}(H/\widetilde{Z}_{n-1}(H))$ is an ideal by Corollary \ref{C(H/K)AlmId} and the induction hypothesis.
\end{proof}
The following lemma is the Lie ring analogue of \cite[Proposition 3.27]{hempel}.
\begin{lemma}\label{fin[]Alm}
    Let $\mathfrak{g}$ be a definable hereditarily $\widetilde{\mathfrak{M}}_c$-Lie ring, $K\leq \mathfrak{g}$ a definable almost ideal, and $H\leq \mathfrak{g}$ a definable subgroup. Then
    $$I:=[\widetilde{C}_{\mathfrak{g}}(H/K),\widetilde{C}_{H}(\widetilde{C}_{\mathfrak{g}}(H/K)/K)]$$
    is almost contained in $K$. Moreover, if $H$ is an almost ideal which is a Lie subring of $\mathfrak{g}$, then $I$ is invariant under the adjoint action of $H$.
\end{lemma}
\begin{proof}
Denote $\mathfrak{b}:=\widetilde{C}_{\mathfrak{g}}(H/K)$ and $W:=\widetilde{C}_{H}(\widetilde{C}_{\mathfrak{g}}(H/K)/K)$. By definition, for every $w\in W$, the subgroup $([\mathfrak{b},w]+K)/K$ is finite in $(\mathfrak{g}/K,+)$. By compactness, and up to working in a sufficiently saturated structure, there is a maximum $n$ on $|([\mathfrak{b},w]+K)/K|$. Fix $u\in W$ with $[\mathfrak{b},u]+K/K$ of cardinality $n$. Take a transversal $\{b_1=0,\ldots,b_n\}$ of $C_{\mathfrak{b}}(u/K)$ in $\mathfrak{b}$, and denote $C:=\bigcap_{i\neq j=1}^n C_W(b_i-b_j/K)$. Since $C_H(b/K)$ has finite index in $H$ for every $b\in \mathfrak{b}$, the subgroup $C$ has finite index in $W$, and let $\{u=w_1,\ldots,w_m\}$ be a transversal of $C$ in $W$. Let 
$$F:=\sum_{i=1}^m [\mathfrak{b}, w_i]+K\leq (\mathfrak{g}/K,+).$$
We claim that
 $$\{[b, w]:\ b\in \mathfrak{b},w\in W\}+K\leq F$$
 For every $v\in W\setminus C$, there exist some $c\in C$ and $w_i\in \{w_j\}_{j\leq m}\setminus\{0\}$ such that $v=c+w_i$. Then $[\mathfrak{b},v]=[\mathfrak{b},c+w_i]\leq F+[\mathfrak{b},c]$. Thus, it suffices to show that $[\mathfrak{b},c]\leq F$ for every $c\in C$. Fix $c\in C$, then
 $$[\mathfrak{b},c]\leq [\mathfrak{b},c-u]+[\mathfrak{b},u]\leq [\mathfrak{b},c-u]+F.$$
Hence, it suffices to show that $[\mathfrak{b},c-u]\leq F$. But, for $1\leq i\leq n$, we have that $[b_i,c-u]=-[b_i,u]+K$, which are pairwise different. By the maximality of the orbit of $u$, we conclude that $[\mathfrak{b},c-u]\leq [\mathfrak{b},u]+K\leq F$. In conclusion, we have that $[\mathfrak{b},W]\leq F$, and the claim follows.\\
 For the final assertion, assume that $H$ is an almost ideal. Then, by Lemma \ref{almide1}, the Lie subring $\mathfrak{b}\sqsubseteq \mathfrak{g}$ is an ideal of $\mathfrak{g}$. To verify the moreover part, it suffices to prove that $[h,[b,w]]\in [\mathfrak{b},W]$ for every triple $(b,w,h)\in \mathfrak{b}\times W\times H$. Since $$[h,[b,w]]=-[w,[h,b]]-[b,[w,h]]$$
 and $W$ is normalised by $H$ by Lemma \ref{almide1}, we conclude that $[b,[h,w]]\in [\mathfrak{b},W]$.
\end{proof}
In particular, if $(\mathfrak{g},V)$ is a definable $\mathfrak{g}$-module such that $V\rtimes \mathfrak{g}$ is hereditarily $\widetilde{\mathfrak{M}}_c$, then it follows easily from Lemma \ref{fin[]Alm} applied to the Lie ring $V\rtimes \mathfrak{g}$ that $[\widetilde{C}_{\mathfrak{g}}(V),\widetilde{C}_{V}(\mathfrak{g})]$ is finite.
\begin{lemma}\label{fin[]}
    Let $(\mathfrak{g},V)$ be a definable module such that $V\rtimes \mathfrak{g}$ is hereditarily $\widetilde{\mathfrak{M}}_c$. Then $[\widetilde{C}_{\mathfrak{g}}(V),\widetilde{C}_{V}(\mathfrak{g})]$ is finite.
\end{lemma}
\section{Definable envelopes}\label{DEfEnv}
In this section, we prove Theorems \ref{Mthm: DefEnvNil} and \ref{Mthm: DefEnvSol}, which we recall.
\DefEnvNil*
\DefEnvSol*
A consequence of these theorems is that, in a finite-dimensional Lie ring, the radical and the Fitting ideal are definable, and are soluble and nilpotent, respectively (see Theorems \ref{FitFinDim} and \ref{RadIdeFinDim}). Moreover, following an argument similar to \cite{hempel}, we verify in Section \ref{FitInHer} that the Fitting ideal of a hereditarily $\widetilde{\mathfrak{M}}_c$-Lie ring is definable and nilpotent (Theorem \ref{Mthm: DefFit}).\\
We begin by proving that, for each almost nilpotent Lie subring $\mathfrak{h}$ of a hereditarily $\widetilde{\mathfrak{M}}_c$-Lie ring, there exists a definable almost nilpotent Lie ring that almost contains the Lie subring $\mathfrak{h}$.
\begin{lemma}\label{AlmNilEmb}
    Let $\mathfrak{g}$ be a definable hereditarily $\widetilde{\mathfrak{M}}_c$-Lie ring and $\mathfrak{h}$ an almost nilpotent Lie subring. Then $\mathfrak{h}$ is almost contained in a definable almost nilpotent Lie subring $\mathfrak{b}$ of at most the same almost nilpotency class of $\mathfrak{h}$ such that $N_{\mathfrak{g}}(\mathfrak{b})\geq N_{\mathfrak{g}}(\mathfrak{h})$.
\end{lemma}
\begin{proof}
    We proceed by induction on the almost nilpotency class of $\mathfrak{h}$.\\
    Assume first that $\mathfrak{h}$ is almost abelian. Let $\mathcal{C}=\{C_{\mathfrak{g}}(h)\}_{h\in \mathfrak{h}}$ and let $C:=\bigcap_{i=1}^m C_{\mathfrak{g}}(h_i)$ be a centraliser of minimal $\widetilde{\mathfrak{M}}_c$-dimension in $\mathcal{C}$ (Definition \ref{Def: McDim}). We show that $C$ almost contains $\mathfrak{h}$ and that $N_{\mathfrak{g}}(\mathfrak{h})\leq \widetilde{N}_{\mathfrak{g}}(C)$. Since $C$ is the intersection of finitely many Lie subrings that almost contain $\mathfrak{h}$ (since $\mathfrak{h}$ is almost abelian), $C$ itself almost contains $\mathfrak{h}$. We now prove that $N_{\mathfrak{g}}(\mathfrak{h})\leq \widetilde{N}_{\mathfrak{g}}(C)$. Let $n\in N_{\mathfrak{g}}(\mathfrak{h})$, then $[n,h_i]\in \mathfrak{h}$ by definition for every $i\leq m$. By the minimality of the $\widetilde{\mathfrak{M}}_c$-dimension of $C$, we have that $C_{C}([n,h_i])$ has finite index in $C$. To verify that $n\in \widetilde{N}_{\mathfrak{g}}(C)$, it suffices to show that, for every $i\leq m$, there exists a subgroup $C_i$ of finite index in $C$ such that $[[n,C_i],h_i]=\{0\}$. Let $C_i=C_{C}([n,h_i])$. Then, by the minimality of the $\widetilde{\mathfrak{M}}_c$-dimension of $C$, the subgroup $C_i$ is commensurable with $C$. Moreover 
    $$[[n,C_i],h_i]\leq [C_i,[n,h_i]]+[[h_i,C_i],n]=\{0\},$$
    and, by the arbitrariness of $n\in N_{\mathfrak{g}}(\mathfrak{h})$, we conclude that $N_{\mathfrak{g}}(\mathfrak{h})\leq \widetilde{N}_{\mathfrak{g}}(C)$.\\
    The Lie subring $\widetilde{C}_{\mathfrak{g}}(C)\sqsubseteq \mathfrak{g}$ is such that $N_{\mathfrak{g}}(\widetilde{C}_{\mathfrak{g}}(C))\geq \widetilde{N}_{\mathfrak{g}}(C)\geq N_{\mathfrak{g}}(\mathfrak{h})$ by Corollary \ref{C(H/K)AlmId}. Therefore, also the Lie subring $\mathfrak{b}:=\widetilde{Z}_{\mathfrak{g}}(\widetilde{C}_{\mathfrak{g}}(C))$ is normalised by $N_{\mathfrak{g}}(\mathfrak{h})$. In addition, it follows easily that $\mathfrak{b}$ is almost abelian. We show that $\mathfrak{b}$ almost contains $\mathfrak{h}$. Since $\mathfrak{b}$ equals $\widetilde{C}_{\mathfrak{g}}(C)\cap \widetilde{C}_{\mathfrak{g}}(\widetilde{C}_{\mathfrak{g}}(C))$, it suffices to prove that both $\widetilde{C}_{\mathfrak{g}}(C)$ and $\widetilde{C}_{\mathfrak{g}}(\widetilde{C}_{\mathfrak{g}}(C))$ almost contain $\mathfrak{h}$. The subgroup $\widetilde{C}_{\mathfrak{g}}(C)$ almost contains $\mathfrak{h}$ by the minimality of the $\widetilde{\mathfrak{M}}_c$-dimension of $C$, and $\widetilde{C}_{\mathfrak{g}}(\widetilde{C}_{\mathfrak{g}}(C))\apprge C\apprge \mathfrak{h}$ by Corollary \ref{Cor: DouAlmCen}. In conclusion, the definable Lie subring $\mathfrak{b}$ is almost abelian and almost contains $\mathfrak{h}$.\\ 
    By the induction hypothesis, we may assume that the conclusion of the lemma is true for every Lie subring $\mathfrak{h}_1$ of almost nilpotency class at most $n$ of a hereditarily $\widetilde{\mathfrak{M}}_c$-Lie ring. Let $\mathfrak{h}$ be an almost nilpotent Lie ring of almost nilpotency class $n+1$. Define $\mathcal{C}=\{C_{\mathfrak{g}}(z)\}_{z\in \widetilde{Z}(\mathfrak{h})}$, and let $C$ be an intersection of finitely many elements of $\mathcal{C}$ of minimal $\widetilde{\mathfrak{M}}_c$-dimension. Then, by the definition of almost center, the Lie subring $C$ almost contains $\mathfrak{h}$. Additionally, proceeding as in the proof of the almost abelian case, we obtain that $\widetilde{N}_{\mathfrak{g}}(C)\geq N_{\mathfrak{g}}(\widetilde{Z}(\mathfrak{h}))$. Since $N_{\mathfrak{g}}(\mathfrak{h})\leq N_{\mathfrak{g}}(\widetilde{Z}(\mathfrak{h}))$, we have that $\widetilde{N}_{\mathfrak{g}}(C)$ contains $N_{\mathfrak{g}}(\mathfrak{h})$. Let $\mathfrak{b}_1:=\widetilde{C}_{\mathfrak{g}}(\widetilde{C}_{\mathfrak{g}}(C))$ and $\mathfrak{b}_2:=\widetilde{Z}(\mathfrak{b}_1)$. We show that $\mathfrak{b}_1\apprge \mathfrak{h}$ and $\mathfrak{b}_2\apprge \widetilde{Z}(\mathfrak{h})$. By Corollary \ref{Cor: DouAlmCen}, the Lie ring $\mathfrak{b}_1=\widetilde{C}_{\mathfrak{g}}\widetilde{C}_{\mathfrak{g}}(C)$ almost contains $C\apprge \mathfrak{h}$. To prove that $\mathfrak{b}_2\apprge \widetilde{Z}(\mathfrak{h})$, it suffices to show that $\widetilde{C}_{\mathfrak{g}}(C)$ almost contains $\widetilde{Z}(\mathfrak{h})$, which follows by the minimality of the $\widetilde{\mathfrak{M}}_c$-dimension of $C$. Moreover, $$N_{\mathfrak{g}}(\mathfrak{b}_2)\geq N_{\mathfrak{g}}(\mathfrak{b}_1)\geq N_{\mathfrak{g}}(\widetilde{C}_{\mathfrak{g}}(C))\geq N_{\mathfrak{g}}(\mathfrak{h}).$$
    We may work in $N_{\mathfrak{g}}(\mathfrak{b}_1)$, which contains $\mathfrak{h}$. The Lie ring $(\mathfrak{h}+\mathfrak{b}_2)/\mathfrak{b}_2$ has almost nilpotency class $n$ (as $\mathfrak{b}_2\apprge \widetilde{Z}(\mathfrak{h})$). By the induction hypothesis, there exists a definable Lie subring $\mathfrak{b}_3\sqsubseteq N_{\mathfrak{g}}(\mathfrak{b}_2)$ that almost contains $\mathfrak{h}$ and such that $\mathfrak{b}_3/\mathfrak{b}_2$ is almost nilpotent of almost nilpotency class $n$ with $N_{\mathfrak{g}}(\mathfrak{b}_3)\geq N_{\mathfrak{g}}(\mathfrak{h})$. Let $\mathfrak{b}=\mathfrak{b}_3\cap \mathfrak{b}_1$. Then $\mathfrak{b}$ is a definable Lie subring such that:
    \begin{itemize}
        \item $\mathfrak{b}$ almost contains $\mathfrak{h}$;
        \item $N_{\mathfrak{g}}(\mathfrak{b})\geq N_{\mathfrak{g}}(\mathfrak{h})$;
        \item $\mathfrak{b}/\mathfrak{b}_2$ is almost nilpotent;
        \item $\mathfrak{b}_2\leq \widetilde{Z}(\mathfrak{b})$.
    \end{itemize}
    Therefore, the Lie subring $\mathfrak{b}\sqsubseteq \mathfrak{g}$ is a definable almost nilpotent Lie subring of almost nilpotency class $n+1$ that almost contains $\mathfrak{h}$ and such that $N_{\mathfrak{g}}(\mathfrak{h})\leq N_{\mathfrak{g}}(\mathfrak{b})$. By induction, the lemma is proved.
\end{proof}
An immediate corollary is the following.
\begin{corollary}
    Let $\mathfrak{g}$ be a definable hereditarily $\widetilde{\mathfrak{M}}_c$-Lie ring, and $\mathfrak{h}\mathrel{\unlhd}\mathfrak{g}$ an almost nilpotent ideal. Then $\mathfrak{h}$ is almost contained in a definable almost nilpotent $\mathfrak{g}$-ideal of at most the same almost nilpotency class as $\mathfrak{h}$.
\end{corollary}
We now prove a similar result for almost soluble Lie subrings. 
\begin{lemma}\label{EnvAlmSol}
   Let $\mathfrak{g}$ be a definable hereditarily $\widetilde{\mathfrak{M}}_c$-Lie ring, and $\mathfrak{h}$ an almost soluble Lie subring. Then $\mathfrak{h}$ is almost contained in a definable almost soluble Lie subring $\mathfrak{b}$ with the same almost solubility class as $\mathfrak{h}$. Moreover, if 
   $$\mathfrak{h}=\mathfrak{h}_0\geq \mathfrak{h}_1\geq\ldots\geq \mathfrak{h}_{n}=\{0\}$$
   is an almost abelian series of $\mathfrak{h}$, we can construct an almost abelian series for $\mathfrak{b}$
   $$\mathfrak{b}=\mathfrak{b}_0\geq \mathfrak{b}_1\geq\ldots\geq \mathfrak{b}_n=\{0\}$$
   such that $N_{\mathfrak{g}}(\mathfrak{b}_j)\geq \bigcap_{i=0}^{n} N_{\mathfrak{g}}(\mathfrak{h}_i)$ for every $j\leq n$. 
\end{lemma}
\begin{proof}
    We prove the lemma by induction on the almost solubility class of $\mathfrak{h}$. If $\mathfrak{h}$ is almost abelian, the proof follows from Lemma \ref{AlmNilEmb}. Therefore, assume that $\mathfrak{h}$ has almost solubility class $n+1$ and that the conclusion of the lemma holds for every Lie subring of almost solubility class at most $n$. Let 
    $$\mathfrak{h}=\mathfrak{h}_0\geq \mathfrak{h}_1\geq\ldots\geq \mathfrak{h}_{n+1}=\{0\}$$
    be an almost abelian series for $\mathfrak{h}$. Then $\mathfrak{h}_1$ has almost solubility class at most $n$ and, by the induction hypothesis, it is almost contained in an almost soluble Lie subring $\mathfrak{b}_1$ with an almost abelian series having the desired properties. In particular, since $\mathfrak{h}_i$ is an ideal of $\mathfrak{h}$ for all $i\leq n$, we have that $N_{\mathfrak{g}}(\mathfrak{b}_1)\geq \bigcap_{i\leq n}N_{\mathfrak{g}}(\mathfrak{h}_i)\geq \mathfrak{h}$. After passing to $\bigcap_{i=1}^{n+1}N_{\mathfrak{g}}(\mathfrak{b}_i)/\mathfrak{b}_1$, we obtain that $(\mathfrak{h}+\mathfrak{b}_1)/\mathfrak{b}_1$ is almost abelian. By Lemma \ref{AlmNilEmb}, there exists a definable Lie subring $\mathfrak{b}/\mathfrak{b}_1\sqsubseteq N_{\mathfrak{g}}(\mathfrak{b}_1)/\mathfrak{b}_1$ such that:
    \begin{itemize}
        \item $\mathfrak{b}$ almost contains $\mathfrak{h}$;
        \item $N_{\mathfrak{g}}(\mathfrak{b}/\mathfrak{b}_1)\geq N_{\mathfrak{g}}(\mathfrak{h}+\mathfrak{b}_1/\mathfrak{b}_1)$;
        \item  $\mathfrak{b}/\mathfrak{b}_1$ is almost abelian.
    \end{itemize}
    Therefore, the Lie subring $\mathfrak{b}\sqsubseteq\mathfrak{g}$ is a definable almost soluble Lie subring of almost solubility class $n+1$ that almost contains $\mathfrak{h}$ and that admits an almost abelian series having the desired property. 
\end{proof}
The following corollary is immediate.
\begin{corollary}
    Let $\mathfrak{g}$ be a definable hereditarily $\widetilde{\mathfrak{M}}_c$-Lie ring, and let $\mathfrak{h}$ be an almost soluble ideal admitting an ideal almost abelian series (see Definition \ref{Def:AlmSol}). Then $\mathfrak{h}$ is almost contained in a definable almost soluble ideal of the same almost solubility class, equipped with an ideal almost abelian series. In particular, this holds for soluble ideals. 
\end{corollary}
Let $\mathfrak{g}$ be a hereditarily $\widetilde{\mathfrak{M}}_c$-Lie ring. We now show that an almost nilpotent definable ideal $\mathfrak{h}$ contains a nilpotent definable $\mathfrak{g}$-ideal of finite index, and an almost soluble definable ideal $\mathfrak{i}$ having an ideal almost abelian series contains a soluble $\mathfrak{g}$-ideal of finite index. These results follow from the next lemmas.
\begin{lemma}\label{NilFromAlmNil}
    Let $\mathfrak{g}$ be a hereditarily $\widetilde{\mathfrak{M}}_c$-Lie ring, and let $\mathfrak{h}$ be a definable almost nilpotent Lie subring. Then there exists a definable nilpotent Lie subring $\mathfrak{b}\sqsubseteq \mathfrak{h}$ of finite index in $\mathfrak{h}$ such that $N_{\mathfrak{g}}(\mathfrak{b})\geq N_{\mathfrak{g}}(\mathfrak{h})$.
\end{lemma}
\begin{proof}
    Let
    $$\mathfrak{h}=\widetilde{Z}_n(\mathfrak{h})\geq \widetilde{Z}_{n-1}(\mathfrak{h})\geq\ldots\geq \widetilde{Z}(\mathfrak{h})\geq \{0\}$$
    be the ascending almost central series of $\mathfrak{h}$. Each iterated almost center is normalised by $N_{\mathfrak{g}}(\mathfrak{h})$ by Corollary \ref{C(H/K)AlmId}. Moreover, $\mathfrak{h}$ is almost contained in $\widetilde{C}_{\mathfrak{g}}(\widetilde{Z}_i(\mathfrak{h})/\widetilde{Z}_{i-1}(\mathfrak{h}))$ by Lemma \ref{sym}. Let $C_i:=\widetilde{C}_{\mathfrak{h}}(\widetilde{Z}_{i}(\mathfrak{h})/\widetilde{Z}_{i-1}(\mathfrak{h}))$ for $1\leq i\leq n$. Then, by Lemma \ref{fin[]}, 
    $$A_i:=[C_i,\widetilde{Z}_i(\mathfrak{h})]+\widetilde{Z}_{i-1}(\mathfrak{h})$$
    is a finite Lie subring of $\mathfrak{h}/\widetilde{Z}_{i-1}(\mathfrak{h})$ invariant under the adjoint action of $N_{\mathfrak{g}}(\mathfrak{h})$. Since $C_i$ is normalised by $N_{\mathfrak{g}}(\mathfrak{h})$ by Corollary \ref{C(H/K)AlmId} and has finite index in $\mathfrak{h}$ by Lemma \ref{sym}, also $A_i\sqsubseteq \mathfrak{h}$ is a Lie subring normalised by $N_{\mathfrak{g}}(\mathfrak{h})$. Denote $D_i:=C_{\mathfrak{h}}(A_i/\widetilde{Z}_{i-1}(\mathfrak{h}))$, then $D_i\mathrel{\unlhd} N_{\mathfrak{g}}(\mathfrak{h})$ is a definable ideal of finite index in $\mathfrak{h}$. The Lie subring $\mathfrak{b}:=\bigcap_{i=1}^n (C_i\cap D_i)$ has finite index in $\mathfrak{h}$ and is normalised by $N_{\mathfrak{g}}(\mathfrak{h})$. To prove the lemma, it suffices to show that $\mathfrak{b}^{[2m]}\leq\widetilde{Z}_{n-m}(\mathfrak{h})$ for every $m\leq n$ proceeding by induction on $m$. If $m=0$, then $\mathfrak{b}$ is contained in $\mathfrak{h}=\widetilde{Z}_n(\mathfrak{h})$. Assume now that $\mathfrak{b}^{[2m]}\leq \widetilde{Z}_{n-m}(\mathfrak{h})$. Then $\mathfrak{b}^{[2m+1]}:=[\mathfrak{b},\mathfrak{b}^{[2m]}]$ is contained in $[C_{n-m},\widetilde{Z}_{n-m}(\mathfrak{h})]\leq A_{n-m}$ by definition of $C_{n-m}$. Consequently, $\mathfrak{b}^{[2m+2]}=[\mathfrak{b},\mathfrak{b}^{[2m+1]}]$ is contained in $[D_{n-m},A_{n-m}]\leq \widetilde{Z}_{n-(m+1)}(\mathfrak{h})$. By the induction hypothesis, we conclude that $\mathfrak{b}^{[2n]}\leq \widetilde{Z}_0(\mathfrak{h})=\{0\}$ and so $\mathfrak{b}$ is nilpotent of nilpotency class at most $2n$.
\end{proof}
Theorem \ref{Mthm: DefEnvNil} follows easily from Lemma \ref{NilFromAlmNil} and the following easy fact.
\begin{fact}\label{SumNilIde}
    Let $\mathfrak{g}$ be a Lie ring. Then the sum of two nilpotent ideals of $\mathfrak{g}$ is still nilpotent.
\end{fact}
\DefEnvNil*
\begin{proof}
    By Lemma \ref{AlmNilEmb}, there exists an almost nilpotent definable ideal $\mathfrak{b}$ that almost contains $\mathfrak{h}$. By Lemma \ref{NilFromAlmNil}, there exists a definable nilpotent ideal $\mathfrak{b}_2$ that almost contains $\mathfrak{b}$, and so also $\mathfrak{h}$. Hence, the Lie subring $\mathfrak{h}+\mathfrak{b}_2$ is a nilpotent ideal containing $\mathfrak{h}$. Moreover, $\mathfrak{h}+\mathfrak{b}_2$ is definable, being a finite extension of a definable Lie subring.
\end{proof}
We can obtain a similar result for almost soluble Lie rings.
\begin{lemma}\label{SolFromAlmSol}
    Let $\mathfrak{g}$ be a definable hereditarily $\widetilde{\mathfrak{M}}_c$-Lie ring, and let $\mathfrak{h}$ be a definable almost soluble Lie subring having an almost abelian series normalised by $H\geq \mathfrak{h}$. Then there exists a definable soluble Lie subring $\mathfrak{b}\sqsubseteq \mathfrak{h}$ of finite index normalised by $H$.
\end{lemma}
\begin{proof}
    Let 
    $$\mathfrak{h}=\mathfrak{h}_0\geq \mathfrak{h}_1\geq \ldots\geq \mathfrak{h}_n= \{0\}$$
    be an almost abelian series of $\mathfrak{h}$ normalised by $H$. By Lemma \ref{fin[]}, the subgroup $[\mathfrak{h}_{m},\mathfrak{h}_m]$ is almost contained in $\mathfrak{h}_{m+1}$. Let $A_m:=[\mathfrak{h}_{m},\mathfrak{h}_m]+\mathfrak{h}_{m+1}$, then $A_m/\mathfrak{h}_{m+1}$ is a finite subgroup in $\mathfrak{g}/\mathfrak{h}_{m+1}$ normalised by $H$. Therefore, the Lie subring $C_m:=C_H(A_{m}/\mathfrak{h}_{m+1})$ has finite index in $H\geq \mathfrak{h}$. Define $\mathfrak{b}:=\mathfrak{h}\cap \bigcap_{m=0}^{n-1} C_m$. Then $\mathfrak{b}$ is a definable Lie subring of finite index in $\mathfrak{h}$ normalised by $H$. We verify by induction on $m\leq n$ that $\mathfrak{b}^{(2m)}\leq \mathfrak{h}_m$. If $m=0$, then $\mathfrak{b}^{(0)}=\mathfrak{b}\sqsubseteq \mathfrak{h}=\mathfrak{h}^{(0)}$. By the induction hypothesis, assume that the conclusion holds for every $j\leq m$. Therefore, the Lie subring $[\mathfrak{b}^{(2m)},\mathfrak{b}^{(2m)}]$ is contained in $[\mathfrak{h}_m,\mathfrak{h}_m]$. Hence, 
    $$\mathfrak{b}^{(2m+2)}\leq [[\mathfrak{h}_m,\mathfrak{h}_m],\mathfrak{b}]=[A_m,\mathfrak{b}]\leq \mathfrak{h}_{m+1}.$$
    By induction, the conclusion of the lemma follows.
\end{proof}
We conclude this section with the proof of Theorem \ref{Mthm: DefEnvSol}. We need the following immediate fact.
\begin{fact}\label{f:sumsolide}
    Let $\mathfrak{g}$ be a Lie ring, and let $\mathfrak{h},\mathfrak{k}$ be two soluble Lie rings such that $\mathfrak{h}\subseteq N_{\mathfrak{g}}(\mathfrak{k})$. Then $\mathfrak{h}+\mathfrak{k}$ is soluble.
\end{fact}
\DefEnvSol*
\begin{proof}
    By Lemma \ref{EnvAlmSol}, the Lie subring $\mathfrak{h}\sqsubseteq \mathfrak{g}$ is almost contained in an almost soluble ideal $\mathfrak{b}_1$ with an ideal almost abelian series. By Lemma \ref{SolFromAlmSol}, there exists a soluble definable ideal $\mathfrak{b}_2$ of finite index in $\mathfrak{b}_1$. By Fact \ref{f:sumsolide}, $\mathfrak{b}:=\mathfrak{b}_2+\mathfrak{h}$ is soluble. Moreover, $\mathfrak{b}$ is definable, being a finite extension of $\mathfrak{b}_2$.
\end{proof}
\section{Fitting in hereditarily $\widetilde{\mathfrak{M}}_c$-Lie rings}\label{FitInHer}
We now show that the Fitting ideal of a hereditarily $\widetilde{\mathfrak{M}}_c$-Lie ring is nilpotent. We follow the strategy of the proof for the nilpotency of the Fitting subgroup of a $\widetilde{\mathfrak{M}}_c$-group \cite[Section 4]{hempel}. \\
By Fact \ref{SumNilIde}, the Fitting ideal is \emph{locally nilpotent}.
\begin{definition}
    Let $\mathfrak{g}$ be a Lie ring. We say that $\mathfrak{g}$ is \emph{locally nilpotent} if for every finite subset $X$ of $\mathfrak{g}$, the Lie subring generated by $X$ is nilpotent.
\end{definition}
\begin{fact}
    Let $\mathfrak{g}$ be a Lie ring. Then $F(\mathfrak{g})$ is locally nilpotent.
\end{fact}
We first prove that the Fitting ideal is soluble.
\begin{lemma}\label{sol}
Let $\mathfrak{g}$ be a definable hereditarily $\widetilde{\mathfrak{M}}_c$-Lie ring. Then $F(\mathfrak{g})$ is soluble. 
\end{lemma}
\begin{proof}
We denote $F(\mathfrak{g})$ by $I$. Let $n\in \mathbb{N}$ be maximal such that there exist $g_1,\ldots,g_n\in \mathfrak{g}$ such that $C_{\mathfrak{g}}(g_1,\ldots,g_j)$ has infinite index in $C_{\mathfrak{g}}(g_1,\ldots,g_{j-1})$ for every $1\leq j\leq n$. We prove by reverse induction on $i\leq n$ that for every $g_1,\ldots,g_i$ such that $C_{\mathfrak{g}}(g_1,\ldots,g_j)$ has infinite index in $C_{\mathfrak{g}}(g_1,\ldots,g_{j-1})$ for every $j\leq i$, we have $C_I(g_1,\ldots,g_i)$ is soluble.\\
If $i=n$, then $C_\mathfrak{g}(g_1,\ldots,g_n)$ is almost contained in $\widetilde{Z}(\mathfrak{g})$. Indeed, by the maximality of $n$, every $g\in \mathfrak{g}$ belongs to $\widetilde{C}_{\mathfrak{g}}(C_\mathfrak{g}(g_1,\ldots,g_n))$. Therefore, by Lemma \ref{sym}, we have that $C_{\mathfrak{g}}(g_1,\ldots,g_n)\apprle \widetilde{Z}(\mathfrak{g})$. Since $\widetilde{Z}(\mathfrak{g})$ is almost contained in a definable nilpotent ideal $I_1$ of $\mathfrak{g}$ by Lemma \ref{NilFromAlmNil}, we obtain that $C_{I}(g_1,\ldots,g_n)$ is almost contained in the nilpotent ideal $I_1\cap I$. Let $\overline{g}$ be a transversal of $I_1\cap C_{I}(g_1,\ldots,g_n)$ in $C_{I}(g_1,\ldots,g_n)$, and let $I_2$ be the nilpotent ideal of $\mathfrak{g}$ generated by $\overline{g}$. Then $C_{I}(g_1,\ldots,g_n)$ is contained in the soluble $\mathfrak{g}$-ideal $I_1+I_2$, and so also $C_{I}(g_1,\ldots,g_n)$ is soluble.\\  
We now assume, by the reverse induction hypothesis, that $C_I(g_1,\ldots,g_{i-1},g)$ is soluble for every $g\in \mathfrak{g}$ such that $C_{\mathfrak{g}}(g_1,\ldots,g_{i-1},g)$ has infinite index in $C_{\mathfrak{g}}(g_1,\ldots,g_{i-1})$. We prove that $C_{I}(g_1,\ldots,g_{i-1})$ is soluble. Since we are only interested in $C_{I}(g_1,\ldots,g_{i-1})$, we may replace $\mathfrak{g}$ with $C_\mathfrak{g}(g_1,\ldots,g_{i-1})$ and $I$ with $C_{I}(g_1,\ldots,g_{i-1})$. By induction hypothesis, $C_I(g)$ is soluble for every $g\in \mathfrak{g}\setminus \widetilde{Z}(\mathfrak{g})$. Note that $I$ cannot be contained in $\widetilde{Z}(\mathfrak{g})$, otherwise $I$ would be soluble by the argument above.\\
Let $n,d$ be the natural numbers given by the hereditarily $\widetilde{\mathfrak{M}}_c$-condition applied to the family $\{C_{\mathfrak{g}}(i/\widetilde{Z}(\mathfrak{g}))\}_{i\in I}$. As $I$ is locally nilpotent and $I\not\leq \widetilde{Z}(\mathfrak{g})$, one can find a nilpotent Lie subring $I_0\sqsubseteq I$ such that $I_0/(\widetilde{Z}(\mathfrak{g})\cap I_0)$ is non-trivial. Indeed, it suffices to take the nilpotent ideal generated by some finite set of elements in $I\setminus \widetilde{Z}(\mathfrak{g})$. Since $I_0$ is nilpotent, $C_{I_0}(I_0/\widetilde{Z}(\mathfrak{g}))$ strictly contains $\widetilde{Z}(\mathfrak{g})\cap I_0=\widetilde{C}_{I_0}(\mathfrak{g})$. Fix some $i_0\in C_{I_0}(I_0/\widetilde{C}_{I_0}(\mathfrak{g}))\setminus \widetilde{C}_{I_0}(\mathfrak{g})$. If the index of $C_{I}(i_0/\widetilde{Z}(\mathfrak{g}))$ in $I$ is greater than $d$, then, working as above, we may find a nilpotent Lie subring $I_1\sqsubseteq I$ containing $I_0$ such that $C_{I_1}(i_0/\widetilde{Z}(\mathfrak{g}))$ has index greater than $d$ in $I_1$. Choose an element $i_1\in C_{I_1}(I_1/\widetilde{Z}(\mathfrak{g}))\setminus \widetilde{Z}(\mathfrak{g})$. Then $C_{I}(i_1/\widetilde{Z}(\mathfrak{g}))\geq I_1$ and so $C_{I}(i_0,i_1/\widetilde{Z}(\mathfrak{g}))$ has index greater than $d$ in $C_{I}(i_1/\widetilde{Z}(\mathfrak{g})$. If $C_{I}(i_1/\widetilde{Z}(\mathfrak{g})$ has index greater than $d$ in $I$, we can iterate the previous process, and find $i_2\in I$ such that $$|C_{I}(i_1,i_2/\widetilde{Z}(\mathfrak{g})):C_{I}(i_0,i_1,i_2/\widetilde{Z}(\mathfrak{g})|,|C_{I}(i_2/\widetilde{Z}(\mathfrak{g})):C_I(i_1,i_2/\widetilde{Z}(\mathfrak{g}))|\geq d.$$
By the hereditary $\widetilde{\mathfrak{M}}_c$-condition, this process must end after at most $n$ steps. Hence, one may find $i\in I\setminus\widetilde{Z}(\mathfrak{g})$ such that $C_I(i/\widetilde{Z}(\mathfrak{g}))$ has index at most $d$ in $I$. Since $i\not\in \widetilde{Z}(\mathfrak{g})$, the centraliser $C_{I}(i)$ is soluble by the assumption on $\mathfrak{g}$.\\
The $\mathfrak{g}$-ideal $N:=[\widetilde{Z}(\mathfrak{g}),\widetilde{C}_{\mathfrak{g}}(\widetilde{Z}(\mathfrak{g}))]$ is finite by Lemma \ref{fin[]}. Let $\mathfrak{g}_1:=C_{\mathfrak{g}}(N)\cap \widetilde{C}(\widetilde{Z}(\mathfrak{g}))$. As $N$ is a finite ideal and by Lemma \ref{sym}, $\mathfrak{g}_1$ is a definable ideal of finite index in $\mathfrak{g}$. We may substitute $\mathfrak{g}$ with $\mathfrak{g}_1$ and $I$ with $I\cap \mathfrak{g}_1$. Indeed, $I/(I\cap \mathfrak{g}_1)$ is finite and so nilpotent by the local nilpotency of $I$. Therefore, we may assume $N\leq Z(\mathfrak{g})$. Define the map 
    $$\ad_i: C_I(i/N)\ni x\mapsto [i,x]\in N,$$
    whose kernel coincides with $C_I(i)$. We verify that $C_I(i)$ is an ideal of $C_I(i/N)$. Indeed, for every $g\in C_I(i)$ and $g'\in C_I(i/N)$, we have that 
    $$[[g,g'],i]=[g',[i,g]]+[g,[g',i]]\in 0+[g,N]=0.$$
    Then $C_I(i/N)$ is soluble, since both $C_I(i/N)/C_I(i)\simeq \ad_i(C_I(i/N))\leq N$ and $C_I(i)$ are soluble.\\
    The map
    $$\phi_i:C_I(i/\widetilde{C}_I(\mathfrak{g}))\ni x\mapsto [i,x]+N\in (\widetilde{C}_I(\mathfrak{g})+N)/N.$$
    is a well-defined group homomorphism. The kernel of $\phi_i$ coincides with $C_I(i/N)$, which is soluble by the previous proof. Moreover $C_I(i/N)$ is an ideal of $C_I(i/\widetilde{C}_I(\mathfrak{g}))$. Indeed, for every $g\in C_I(i/N)$ and $g'\in C_I(i/\widetilde{C}_I(\mathfrak{g}))$, we have that 
    $$[[g,g'],i]=[g',[i,g]]+[g,[g',i]]\in [g',\widetilde{C}_I(\mathfrak{g})]+[g,N]\leq N+N=N$$
    since $[g,\widetilde{C}_I(\mathfrak{g})]\leq [I,\widetilde{Z}(\mathfrak{g})]\leq N$ by definition.\\
    Therefore $\mathfrak{s}:=C_I(i/\widetilde{C}_I(\mathfrak{g}))$ is a soluble Lie subring of finite index in $I$. Let $a_1,\ldots,a_n$ be a transversal of $\mathfrak{s}$ in $I$, and let $J$ be the nilpotent ideal of $\mathfrak{g}$ generated by $a_1,\ldots,a_n$. Then $J+\mathfrak{s}\sqsubseteq \mathfrak{g}$ is a soluble Lie subring containing $I$, and so also $I$ is soluble. By induction, we conclude that $F(\mathfrak{g})$ is soluble. 
\end{proof}
\begin{lemma}\label{nilAct}
    Let $\mathfrak{g}$ be a definable hereditarily $\widetilde{\mathfrak{M}}_c$ Lie ring. Let $L$ and $A$ be definable sections of $\mathfrak{g}$, i.e., definable Lie subrings of the quotient of $\mathfrak{g}$ by a definable ideal of $\mathfrak{g}$. Assume that $A$ is abelian and $L$ acts on $A$ by the adjoint action. Suppose moreover that there exists an abelian Lie subring $H\sqsubseteq L$ such that:
    \begin{itemize}
        \item There are elements $(h_i)_{i<\ell}\in H^{\ell}$ and natural numbers $(m_i)_{i<\ell}$ such that $\ad_{h_i}^{m_i}(A)$ is finite;
        \item For every $h\in H$, the index of $C_A(h_0,\ldots,h_{\ell-1},h)$ in $C_A(h_0,\ldots,h_{\ell-1})$ is finite.
    \end{itemize}
    Then there is a definable Lie subring $K\sqsubseteq L$ which almost contains $H$ and a natural number $m\in \mathbb{N}$ such that $\widetilde{C}^m_A(K)$ has finite index in $A$.
\end{lemma}
\begin{proof}
    Let $L,A,H$ and $\overline{h}=(h_i)_{i<\ell}$ be as in the statement of the lemma. Since $\mathfrak{g}$ is a hereditarily $\widetilde{\mathfrak{M}}_c$-Lie ring,
    $$K:=\widetilde{C}_{C_L(\overline{h})}(C_A(\overline{h}))$$
 is definable and contains $H$, by the assumption and the abelianity of $H$. Let $m$ be equal to $1+\sum_{i=0}^{\ell-1} (m_i-1)$, and fix an arbitrary tuple $\overline{n}=(n_0,\ldots,n_{m-1})\in \ell^{\times m}$. By the pigeonhole principle, there exists at least one $i<\ell$ such that the value $i$ occurs at least $m_i$ times in the tuple $\overline{n}$. By the assumption on $H$, we have that
    $$[h_{n_0},[h_{n_1},\ldots[h_{n_{m-1}},A]\ldots]]$$
    is finite. Thus $[h_{n_1},\dots[h_{n_{m-1}},A]\dots]\apprle C_A(h_{n_0})$. This holds for every $h_i$ and so 
    $$[h_{n_1},\ldots[h_{n_{m-1}},A]\ldots]\apprle C_A(\overline{h}).$$
    Since $C_{A}(k)\apprge C_{A}(\overline{h})$ for every $k\in K$, we have that
    $$[h_{n_1},\ldots[h_{n_{m-1}},A]\ldots]\apprle C_A(k),$$
    and hence $[k,[h_{n_1},\ldots[h_{n_{m-1}},A]\ldots]$ is finite. By commutation, and repeating the previous argument, we obtain that $[k_{n_0},\ldots[k_{n_{m-1}},A]\ldots]$ is finite for every $k_0,\ldots,k_{n_{m-1}}$ in $K$. Therefore $K\leq \widetilde{C}_{\mathfrak{g}}([k_{n_2},\ldots[k_{n_{m-1}},A]\ldots])$ and so $\widetilde{C}_{\mathfrak{g}}(K)\apprge [k_{n_2},\ldots[k_{n_{m-1}},A]\ldots]$ by Lemma \ref{sym}. Iterating the proof, we obtain that $A\apprle \widetilde{C}_A^m(K)$.
\end{proof}
We now have all the tools to show that the Fitting ideal of a hereditarily $\widetilde{\mathfrak{M}}_c$-Lie ring is nilpotent.
\begin{theorem}\label{ProFitHerLie}
    Let $\mathfrak{g}$ be a hereditarily $\widetilde{\mathfrak{M}_c}$-Lie ring. Then $F(\mathfrak{g})$ is definable and nilpotent. 
\end{theorem}
\begin{proof}
    The Fitting ideal is soluble by Lemma \ref{sol}. Hence, there exists some $m<\omega$ such that $F(\mathfrak{g})^{(m)}=\{0\}$. We prove by reverse induction on $n\leq m$ that $F(\mathfrak{g})^{(n)}$ is nilpotent. If $n=m$, then $F(\mathfrak{g})^{(m)}=\{0\}$ is trivially nilpotent.\\
    At each stage, it actually suffices to verify that $F(\mathfrak{g})^{(n)}$ is almost nilpotent. Indeed, if $F(\mathfrak{g})^{(n)}$ is almost nilpotent, then it is almost contained in a definable nilpotent ideal $I$ by Lemmas \ref{AlmNilEmb} and \ref{NilFromAlmNil}. Therefore, $F(\mathfrak{g})^{(n)}\leq I+I_1$, where $I_1$ is the nilpotent ideal generated by a transversal of $I\cap F(\mathfrak{g})^{(n)}$ in $F(\mathfrak{g})^{(n)}$. Then $F(\mathfrak{g})^{(n)}$ is nilpotent by Fact \ref{SumNilIde}.\\
    Assume, by the reverse induction hypothesis, that $F(\mathfrak{g})^{(n+1)}$ is nilpotent. By Theorem \ref{Mthm: DefEnvNil}, there exists a definable nilpotent $\mathfrak{g}$-ideal $N$ containing $F(\mathfrak{g})^{(n+1)}$. Since $N$ is nilpotent, say of class $k$, there exists a series $\{N_i:=Z_{k-i}(N)\}_{i\leq k}$ of definable ideals of $\mathfrak{g}$ such that $[N,N_i]\leq N_{i+1}$ for every $i<k$. The adjoint action of $\mathfrak{g}/N$ on $N_i/N_{i+1}$ is well defined for every $i< k$, since $N$ acts trivially on $N_i/N_{i+1}$ for every $i<k$. Since $F(\mathfrak{g})$ is the sum of the nilpotent ideals of $\mathfrak{g}$, we have that, for every $g\in F(\mathfrak{g})^{(n)}$, there exists a nilpotent $\mathfrak{g}$-ideal $H_g\leq F(\mathfrak{g})$ that contains $g$. Since $H_g+N$ is again nilpotent (being the sum of two nilpotent ideals in $\mathfrak{g}$), there exists some $m_g\in \mathbb{N}$ such that $\operatorname{ad}^{m_g}_g(N)$ is trivial.\\
   In particular, this implies that for every $i\leq k$, we have that $\operatorname{ad}^{m_g}_{g}(N_i)=0$. Moreover, by the hereditarily $\widetilde{\mathfrak{M}}_c$ condition, for some natural $\ell$ there exist $h_0+N,\ldots,h_{\ell-1}+N$ in $(F(\mathfrak{g})^{(n)}+N)/N$ such that, for every $h+N\in (F(\mathfrak{g})^{(n)}+N)/N$, the index of $C_{\mathfrak{g}/N}(h_0,\ldots,h_{\ell-1},h/N)$ in $C_{\mathfrak{g}/N}(h_0,\ldots,h_{\ell-1}/N)$ is finite. Note that $(F(\mathfrak{g})^{(n)}+N)/N$ is abelian, as $F^{(n+1)}\leq N$. Then, for every $i<k$, we can apply Lemma \ref{nilAct} with $L=\mathfrak{g}/N, A=N_i/N_{i+1}$ and $H=(F(\mathfrak{g})^{(n)}+N)/N$. Therefore, for every $i<k$, there exists a definable Lie subring $K_i$ almost containing $F(\mathfrak{g})^{(n)}$ such that $\widetilde{C}^{m_i}_{\mathfrak{g}}(K_i/N_{i+1})\apprge N_i$. Define $K=\bigcap_{i=0}^{k-1} K_i$, then $K$ almost contains $F(\mathfrak{g})^{(n)}$ and $N_i\apprle \widetilde{C}^{m}_{\mathfrak{g}}(K/N_{i+1})$ for every $i<k$ for $m=\max\{m_i\}_{i< k}$. Finally, the Lie subring $F(\mathfrak{g})^{(n)}+N/N\sqsubseteq \mathfrak{g}/N$ is an abelian ideal of $\mathfrak{g}/N$, and so $F(\mathfrak{g})^{(n)}/N$ is almost contained in an almost nilpotent ideal $H/N\mathrel{\unlhd} \mathfrak{g}/N$ by Lemma \ref{AlmNilEmb}. Denote $\mathfrak{b}=K\cap H$, then $\mathfrak{b}$ is a definable Lie ring that almost contains $F(\mathfrak{g})^{(n)}$. Moreover, $\mathfrak{b}$ is almost nilpotent since $\widetilde{Z}_{\sum_{i=0}^{k-1} m_i}(\mathfrak{b})$ almost contains $N\cap \mathfrak{b}$ by the argument above and $\mathfrak{b}/\widetilde{Z}_{\sum_{i=1}^n m_i}(\mathfrak{b})$ is almost abelian by the definition of $H$. Consequently, the Lie ring $\mathfrak{b}$ is almost nilpotent, and the same holds for $F(\mathfrak{g})^{(n)}$. By induction, we conclude that $F(\mathfrak{g})$ is nilpotent.\\
   By Theorem \ref{Mthm: DefEnvNil}, $F(\mathfrak{g})$ is almost contained in a definable nilpotent $\mathfrak{g}$-ideal $I$ of finite index. As $I\leq F(\mathfrak{g})$, we have that $F(\mathfrak{g})$ is a finite extension of a definable Lie ring, and so itself definable.
\end{proof}
\section{Radical in finite-dimensional Lie rings}
We now prove that the radical ideal of a finite-dimensional Lie ring is soluble and definable.\\
We recall Theorem \ref{ThmB}, whose proof can be found in \cite{invitti2026lie}. This theorem allows us to use the tools of Section \ref{AlmostLiering} in the finite-dimensional setting.
\begin{theorem}\label{ThmB}
    Let $G$ be a definable finite-dimensional group. Then, for every family of uniformly definable subgroups $\{H_i\}_{i\in I}$, there exist $n,k\in \mathbb{N}$ such that there are no subfamilies $\{H_{j}\}_{j=1}^N$ with $N>n$ such that $|\bigcap_{j\leq m} H_j:\bigcap_{j\leq m+1} H_{j}|\geq k$ for every $1\leq m<N$.
\end{theorem}
We  prove, by a more direct argument than for hereditarily $\widetilde{\mathfrak{M}}_c$-Lie rings, that the Fitting ideal is nilpotent and definable.\\
We begin by showing that, in a finite-dimensional framework, every locally nilpotent Lie subring is almost nilpotent. In particular, this holds for the Fitting ideal, which is locally nilpotent by Fact \ref{SumNilIde}.
\begin{lemma}\label{AlmNilFinDim}
Let $\mathfrak{g}$ be a finite-dimensional Lie ring, and let $\mathfrak{h}\sqsubseteq \mathfrak{g}$ be a locally nilpotent Lie subring. Then $\mathfrak{h}$ is almost nilpotent. In particular, the Fitting ideal is almost nilpotent.
\end{lemma}
\begin{proof}
If $\mathfrak{h}$ is finite, then $\mathfrak{h}$ is nilpotent by the local nilpotency assumption.\\
Assume, towards a contradiction, that the conclusion fails. Let $\mathfrak{g}$ and $\mathfrak{h}$ be a counterexample with $\mathfrak{g}$ of minimal dimension. In particular, there is no definable Lie subring $\mathfrak{g}_1$ containing $\mathfrak{h}$ such that $\dim(\mathfrak{g}_1)<\dim(\mathfrak{g})$.\\
We prove that $\widetilde{Z}(\mathfrak{g})$ is finite. Assume otherwise. Then $\mathfrak{g}/\widetilde{Z}(\mathfrak{g})$ has strictly smaller dimension than $\mathfrak{g}$ and $(\mathfrak{h}+\widetilde{Z}(\mathfrak{g}))/\widetilde{Z}(\mathfrak{g})$ is again locally nilpotent. By the induction hypothesis, we have that $(\mathfrak{h}+\widetilde{Z}(\mathfrak{g}))/\widetilde{Z}(\mathfrak{g})$ is almost nilpotent, and the same holds for $\mathfrak{h}$. \\
After passing to $\mathfrak{g}/\widetilde{Z}(\mathfrak{g})$, we may assume that $\widetilde{Z}(\mathfrak{g})$ is trivial by Corollary \ref{g/Z(g)}. Let $\mathcal{C}=\{C_{\mathfrak{g}}(h)\}_{h\in \mathfrak{h}}$ be the collection of all centraliser in $\mathfrak{g}$ of an element of $\mathfrak{h}$, and let $C$ be a finite intersection of members of $\mathcal{C}$ of minimal possible dimension. 
\begin{itemize}
    \item Assume first that $\dim(C)=0$. Let $C_1$ be a minimal finite centraliser of a finite tuple in $\mathfrak{h}$. By the local nilpotency of $\mathfrak{h}$, the Lie subring $C_1\cap C_{\mathfrak{g}}(h)$ is non-trivial for every $h\in \mathfrak{h}$. Therefore, by the minimality of $C_1$, we have that $C_1\leq C_{\mathfrak{g}}(h)$ for every $h\in \mathfrak{h}$, and so $C_{\mathfrak{g}}(C_1)$ contains $\mathfrak{h}$. By the minimality of $\dim(\mathfrak{g})$, we obtain that $C_{\mathfrak{g}}(C_1)$ has finite index in $\mathfrak{g}$. Consequently, the ideal $\widetilde{Z}(\mathfrak{g})$ contains $C_1\neq \{0\}$, a contradiction.
    \item Assume now that $C$ is infinite. Then $C\cap C_{\mathfrak{g}}(h)$ has the same dimension as $C$ for every $h\in\mathfrak{h}$. This implies that $\mathfrak{h}\leq \widetilde{C}_{\mathfrak{g}}(C)$. Since $\widetilde{C}_{\mathfrak{g}}(C)$ is definable by Lemma \ref{DefZ} and contains $\mathfrak{h}$, the Lie subring $\widetilde{C}_{\mathfrak{g}}(C)$ has finite index in $\mathfrak{g}$. It follows from Lemma \ref{sym} that $C\apprle \widetilde{Z}(\mathfrak{g})$. Since $C$ is infinite, we obtain a contradiction to the triviality of $\widetilde{Z}(\mathfrak{g})$.
\end{itemize}
\end{proof}
We now prove that the Fitting ideal of a nilpotent finite-dimensional Lie ring is nilpotent and definable.
\begin{theorem}\label{FitFinDim}
    Let $\mathfrak{g}$ be a finite-dimensional Lie ring. Then $F(\mathfrak{g})$ is nilpotent and definable. 
\end{theorem}
\begin{proof}
    By Lemmas \ref{AlmNilEmb} and \ref{AlmNilFinDim}, $F(\mathfrak{g})$ is almost contained in a definable almost nilpotent ideal $\mathfrak{h}$. By Lemma \ref{NilFromAlmNil}, $\mathfrak{h}$ is almost contained in a nilpotent definable ideal $\mathfrak{h}_1$. By definition, $\mathfrak{h}_1\leq F(\mathfrak{g})$, and so $F(\mathfrak{g})$ is a finite extension of the definable and nilpotent ideal $\mathfrak{h}_1$. Then $F(\mathfrak{g})$ is definable and nilpotent by Fact \ref{SumNilIde}.
\end{proof}
We now establish that the radical ideal of a finite-dimensional Lie ring is soluble and definable.
\begin{theorem}\label{RadIdeFinDim}
    Let $\mathfrak{g}$ be a definable Lie ring of finite dimension. Then $R(\mathfrak{g})$ is soluble and definable. 
\end{theorem}
\begin{proof}
    Let $\mathfrak{b}$ be a definable soluble ideal of $\mathfrak{g}$ of maximal dimension. Since every soluble ideal $\mathfrak{b}_1$ in $\mathfrak{g}$ is almost contained in a definable soluble ideal (by Theorem \ref{Mthm: DefEnvSol}), we obtain that $\mathfrak{b}_1$ is almost contained in $\mathfrak{b}$. Therefore $(\mathfrak{b}_1+\mathfrak{b})/\mathfrak{b}$ is finite and contained in $ \widetilde{Z}(\mathfrak{g}/\mathfrak{b})$. Since $\mathfrak{b}_1$ was arbitrary, $R(\mathfrak{g})$ is contained in $\pi^{-1}(\widetilde{Z}(\mathfrak{g}/\mathfrak{b}))$, where $\pi:\mathfrak{g}\to \mathfrak{g}/\mathfrak{b}$ is the natural projection. Since $\pi^{-1}(\widetilde{Z}(\mathfrak{g}/\mathfrak{b}))/\mathfrak{b}$ is almost abelian, and $\mathfrak{b}$ is a soluble definable ideal, the $\mathfrak{g}$-ideal $\pi^{-1}(\widetilde{Z}(\mathfrak{g}/\mathfrak{b}))$ is almost soluble with an ideal almost abelian series. Consequently $\pi^{-1}(\widetilde{Z}(\mathfrak{g}/\mathfrak{b}))$ is almost contained in a definable soluble ideal $\mathfrak{c}$ by Lemma \ref{SolFromAlmSol}. By the maximality of $\dim(\mathfrak{b})$, we have that $\dim(\mathfrak{c})=\dim(\mathfrak{b})$. Therefore $\pi^{-1}(\widetilde{Z}(\mathfrak{g}/\mathfrak{b}))$ is a finite extension of $\mathfrak{b}$, and the same holds for $R(\mathfrak{g})$. Thus, the radical ideal is definable, being a finite extension of a definable ideal. The solubility of $R(\mathfrak{g})$ follows from the fact that $R(\mathfrak{g})$ is locally soluble.
\end{proof}
\section{Conclusion and questions}\label{QuestionLieRing}
It remains open whether the radical ideal of a hereditarily $\widetilde{\mathfrak{M}}_c$-Lie ring is soluble. The analogous problem for groups is among the main lines of research for $\mathfrak{M}_c$-groups, and no known techniques appear capable of providing an effective strategy for its resolution.
\begin{question}
    Let $\mathfrak{g}$ be a hereditarily $\widetilde{\mathfrak{M}}_c$-Lie ring. Is $R(\mathfrak{g})$ soluble and definable?
\end{question}
In a recent paper by Hempel and Karhum{\"a}ki \cite{hempel2026solvability}, the definability and solubility of the radical are proved for pseudofinite hereditarily $\widetilde{\mathfrak{M}}_c$-groups. It is natural to ask whether the same holds for pseudofinite Lie rings.
\begin{question}
     Let $\mathfrak{g}$ be a pseudofinite hereditarily $\widetilde{\mathfrak{M}}_c$-Lie ring. Is $R(\mathfrak{g})$ soluble and definable?
\end{question}


\begin{thebibliography}{99}

\bibitem{AdamaEnv}{\sc R. de Aldama}: ‘‘Definable nilpotent and soluble envelopes in groups without the independence property’’, {\it Mathematical Logic Quarterly} 59(3) (2013), 201--205.

\bibitem{altinel2014definable}{\sc T. Altinel -- P. Baginski}: ‘‘Definable envelopes of nilpotent subgroups of groups with chain conditions on centralizers’’, {\it Proceedings of the American Mathematical Society} 142(5) (2014), 1497--1506.

\bibitem{baudisch1990superstable}{\sc A. Baudisch}: ‘‘On superstable groups’’, {\it Journal of the London Mathematical Society} 42(3) (1990), 452--464.

\bibitem{deloro2023simple}{\sc A. Deloro-- J. Tindzogho Ntsiri}: ‘‘Simple Lie rings of Morley rank 4 (The Spanish Inquisition)’’, {\it Journal of Algebra} 651 (2024), 243--280.

\bibitem{helgason1979differential}{\sc S. Helgason}: ‘‘Differential geometry, Lie groups, and symmetric spaces’’, {\it Academic press} 80 (1979).

\bibitem{hempel}{\sc N. Hempel}: ‘‘Almost group theory’’, {\it Journal of Algebra} 556 (2020), 169--224.

\bibitem{hempel2026solvability}{\sc N. Hempel--U. Karhum{\"a}ki}: ‘‘Solvability of the radical in pseudo-finite groups with the DCC on centralizers up to finite index’’, {\it arXiv preprint arXiv:2605.03735} (2026).

\bibitem{invitti2026lie}{\sc M. Invitti}: ‘‘Lie rings in finite-dimensional theories’’, {\it Annals of Pure and Applied Logic} (2026), 10.1016/j.apal.2026.103880.

\bibitem{knapp1996quick}{\sc A. Knapp}: ‘‘A quick proof of the classification of simple real Lie algebras’’, {\it Proceedings of the American Mathematical Society} 124(10) (1996), 3257--3259.


\bibitem{lascar1985groupes}{\sc D. Lascar}: ‘‘Les groupes $\omega$-stables de rang fini’’, {\it Transactions of the American Mathematical Society} 292(2) (1985), 451--462.
\bibitem{lazard1954groupes}{\sc M. Lazard}: ‘‘Sur les groupes nilpotents et les anneaux de Lie’’, {\it Annales scientifiques de l'{\'E}cole Normale Sup{\'e}rieure} 71(2) (1954), 101--190.
\bibitem{milliet2013definability}{\sc C. Milliet}: ‘‘On the definability of radicals in supersimple groups’’, {\it The Journal of Symbolic Logic} 78(2) (2013), 649--656.
\bibitem{milliet2017definable}{\sc C. Milliet}: ‘‘Definable envelopes in groups having a simple theory’’, {\it Journal of Algebra} 492 (2017), 298--323.
\bibitem{nesin1989non}{\sc A. Nesin}: ‘‘Non-associative rings of finite Morley rank’’, {\it The model theory of groups} 11 (1989), 117--138.

\bibitem{neumann1954groups}{\sc B. H. Neumann}: ‘‘Groups covered by permutable subsets’’, {\it Journal of the London Mathematical Society} 29(2) (1954), 236--248.

\bibitem{palacin2016fitting}{\sc D. Palacin--F.O. Wagner}: ‘‘A Fitting theorem for simple theories’’, {\it Bulletin of the London Mathematical Society} 48(3) (2016), 472--482.

\bibitem{poizat}{\sc B. Poizat}: ‘‘Stable groups’’, {\it American Mathematical Soc.} 87 (2001).
\bibitem{rosengarten1991aleph}{\sc R. A. Rosengarten}: ‘‘Aleph-zero stable Lie algebras’’, {\it Rutgers The State University of New Jersey, School of Graduate Studies} (1991).




\bibitem{schlichting1980operationen}{\sc G. Schlichting}: ‘‘Operationen mit periodischen Stabilisatoren’’, {\it Archiv der Mathematik} 34(1) (1980), 97--99.

\bibitem{serre1966algebres}{\sc J. P. Serre}: ‘‘Algebres de Lie semi-simples complexes’’, (1966).

\bibitem{wagner1995fitting}{\sc F.O. Wagner}: ‘‘The Fitting subgroup of a stable group’’, {\it Journal of Algebra} 174(2) (1995), 599--609.

\bibitem{wagner2000simple}{\sc F.O. Wagner}: ‘‘Simple theories’’, {\it Springer} 503 (2000).

\bibitem{wagner2020dimensional}{\sc F.O. Wagner}: ‘‘Dimensional groups and fields’’, {\it The Journal of Symbolic Logic} 85(3) (2020), 918--936.

\bibitem{zamour2025quelques}{\sc S. Zamour}: ‘‘Quelques r{\'e}sultats sur les anneaux de Lie qui n’ont pas de cha{\^\i}ne infinie de centralisateurs’’, {\it Canadian Mathematical Bulletin} 69(3) (2026), 914--926.



\bibitem{zel1991solution}{\sc E. I. Zel'manov}: ‘‘Solution of the restricted Burnside problem for groups of odd exponent’’, {\it Mathematics of the USSR-Izvestiya} 36(1) (1991), 41--60.


\bibitem{zel1992solution}{\sc E. I. Zel'manov}: ‘‘A solution of the restricted Burnside problem for 2-groups’’, {\it Mathematics of the USSR-Sbornik} 72(2) (1992), 543--565.


\end{thebibliography}
\end{document}